\documentclass[11pt,a4paper]{article}
\usepackage[T1]{fontenc}
\usepackage{lmodern}
\usepackage[margin=24mm]{geometry}
\usepackage{amsmath,amssymb,amsthm}
\usepackage{microtype}
\usepackage{graphicx,booktabs}
\usepackage{enumitem,float}
\usepackage[font=small,labelfont=bf]{caption}
\usepackage{tikz}
\usetikzlibrary{arrows.meta,positioning,calc}
\usepackage[numbers,sort&compress]{natbib}
\usepackage[hidelinks,psdextra]{hyperref}
\hypersetup{
  pdftitle={Binary Identification of FIR Systems under
Nonstationary Noise with Unknown Distributions},
  pdfauthor={Jian Guo, Ying Wang, Wenchao Xue, Yanlong Zhao, and Ji-Feng Zhang}
}

\numberwithin{equation}{section}
\newtheorem{theorem}{Theorem}[section]
\newtheorem{lemma}[theorem]{Lemma}
\newtheorem{proposition}[theorem]{Proposition}
\newtheorem{assumption}{Assumption}
\theoremstyle{remark}
\newtheorem{remark}[theorem]{Remark}

\floatstyle{ruled}
\newfloat{algorithm}{tbp}{loa}
\floatname{algorithm}{Algorithm}
\newenvironment{algorithmic}[1][]{%
  \vspace{3pt}\begin{enumerate}[label=\small\arabic*:,leftmargin=1.8em,
    itemsep=2pt,topsep=4pt,parsep=0pt]}{\end{enumerate}}
\newcommand{\Require}{\item[]\hspace*{-1.8em}\textbf{Require:}\ }
\newcommand{\For}[1]{\item \textbf{for} #1 \textbf{do}}
\newcommand{\State}{\item \hspace*{1em}}
\newcommand{\EndFor}{\item \textbf{end for}}

\makeatletter
\renewcommand{\@maketitle}{%
  \begin{center}
    {\LARGE\bfseries \@title\par}
    \vspace{1.1em}
    {\large \@author\par}
  \end{center}
  \vspace{.5em}}
\makeatother
\newcommand{\email}[1]{\href{mailto:#1}{\mbox{\textnormal{#1}}}}
\newenvironment{keywords}
  {\begin{quotation}\small\noindent\textbf{Keywords.}\ \ignorespaces}
  {\end{quotation}}
\newenvironment{MSCcodes}
  {\begin{quotation}\small\noindent\textbf{MSC codes.}\ \ignorespaces}
  {\end{quotation}}
\newcommand{\doi}[1]{doi: \href{https://doi.org/#1}{\urlstyle{rm}\nolinkurl{#1}}}

\allowdisplaybreaks[1]
\title{Binary Identification of FIR Systems under\\
Nonstationary Noise with Unknown Distributions}
\author{%
Jian Guo\thanks{Department of Applied Mathematics,
The Hong Kong Polytechnic University, Hong Kong
(\email{jiguo@polyu.edu.hk}).}\quad
Ying Wang\thanks{Department of Decision and Control Systems,
KTH Royal Institute of Technology, Stockholm 11428, Sweden,
and State Key Laboratory of Mathematical Sciences,
Academy of Mathematics and Systems Science,
Chinese Academy of Sciences, Beijing 100190, China
(\email{wangying96@amss.ac.cn}). Corresponding author: Ying Wang.}\quad
Wenchao Xue\thanks{State Key Laboratory of Mathematical Sciences,
Academy of Mathematics and Systems Science,
Chinese Academy of Sciences, Beijing 100190, China,
and School of Mathematical Sciences,
University of Chinese Academy of Sciences,
Beijing 100049, China
(\email{wenchaoxue@amss.ac.cn}, \email{ylzhao@amss.ac.cn}).}\quad
Yanlong Zhao\footnotemark[3]\quad
Ji-Feng Zhang\thanks{School of Automation and Electrical Engineering,
Zhongyuan University of Technology,
Zhengzhou 450007, China,
State Key Laboratory of Mathematical Sciences,
Academy of Mathematics and Systems Science,
Chinese Academy of Sciences, Beijing 100190, China,
and School of Mathematical Sciences,
University of Chinese Academy of Sciences,
Beijing 100049, China
(\email{jif@iss.ac.cn}).}
}
\date{}

\begin{document}

\maketitle

\begin{abstract}
This paper studies the identification of stochastic finite impulse
response (FIR) systems from binary observations under unknown
and possibly nonstationary noise distributions.
A fundamental difficulty is that the unknown noise distributions
prevent direct computation of the conditional probabilities
of binary observations, and a fixed threshold generally
precludes observing the sign of the prediction error.
To address this difficulty, we exploit the fact that,
under a conditional median assumption, the true parameter
remains optimal for binary prediction even when the noise
distributions vary with time.
We thus construct a maximum-score estimator by maximizing
the proportion of correct binary predictions, without
specifying or estimating the noise distributions.
By combining geometric arguments with martingale concentration
inequalities, we establish strong consistency and an almost sure
parameter error bound of $O((\log(n+1)/n)^{1/3})$,
where $n$ is the sample size.
The analysis imposes no temporal independence,
stationarity, mixing, or moment conditions on the noise.
We further prove that computing the maximum-score estimator
is NP-hard when the FIR order is part of the problem input.
Nevertheless, we show that a single recursive update per
observation suffices to achieve the same almost sure
convergence rate up to logarithmic factors.
The proposed recursive algorithm combines CHKS smoothing
with the proximal gradient approach and uses only the
latest observation and the previous estimate.
We establish a mean-square error bound of $O(n^{-2/3})$
and an almost sure squared error bound of
$o(n^{-2/3}(\log n)^{1+\varepsilon})$ for any $\varepsilon>0$.
In a practical application to building thermal systems,
the proposed binary identification algorithm achieves
a prediction accuracy of $98.37\%$, outperforming all
competing methods on the test data, including those
assuming specific noise distributions or using continuous
output measurements.
\end{abstract}


\section{Introduction}
\label{sec:introduction}

A temperature sensor reports the same bit whether the room
temperature is slightly above or far above a prescribed threshold. Such a reading is sufficient to detect overheating,
but predicting and controlling the room temperature
requires knowledge of how it responds to heating
and environmental changes.
The challenge is to identify these thermal dynamics
from binary observations and the corresponding inputs. The same issue arises in congestion control~\cite{RamakrishnanJain1990}, automotive exhaust gas oxygen sensing~\cite{GagliardiMariTedescoCasavola2021,GuoPeiXueZhaoZhang2026},
and event detection in wireless sensor networks~\cite{MichaelidesPanayiotou2009}.

System identification with binary and quantized observations has been
studied for Wiener systems \cite{ZhaoWangYinZhang2007}, finite impulse
response (FIR) systems \cite{GuoWangYinZhaoZhang2015,GuoZhao2013},
and autoregressive moving average systems \cite{WangLiGuoZhao2023}.
The literature also covers distributed estimation
\cite{WangGuoZhaoZhang2026} and identification from corrupted observations
\cite{GuoPeiXueZhaoZhang2026,GuoXueWangZhangZhang2023,GuoZhang2026Distributed}.
A central question across these problems is what makes a threshold
comparison informative about an unknown parameter
\cite{WangYinZhangZhao2010,WangZhangYin2003}.

One answer is to design the inputs. In the deterministic setting
of \cite{WangZhangYin2003}, inputs are chosen so that successive
comparisons narrow the set of parameters compatible with the data,
with the attainable accuracy depending on the disturbance bound.
A second answer is to exploit the noise. If its conditional distribution
function $F$ is known, an FIR model with regressor $\varphi_k$ and
coefficient vector $\theta$ assigns probability $F(C-\varphi_k^\top\theta)$
to observing an output at or below the threshold $C$. Several recursive
estimators evaluate such probabilities at the current parameter estimate
\cite{GuoZhao2013,WangZhaoZhang2024}.
A third possibility is to design time-varying thresholds.
In \cite{WangZhaoZhangGuo2022}, the threshold is set to the
current predicted output so that each binary observation
gives the sign of the prediction error.
Although this approach requires no knowledge of the noise
distribution, it relies on the ability to adjust the threshold
during data collection.

For an existing monitoring record, the inputs have already been
applied and the sensor threshold may have been fixed by the event
of interest. The noise distribution, in turn, may change with
operating conditions over time.
One approach to an unknown noise distribution is to estimate it
along with the system parameters. In \cite{WangYinZhang2006},
scaled periodic inputs and a parametric representation or
approximation of the distribution function are used.
Joint identification has also been studied for FIR systems
with quantized inputs and outputs \cite{GuoWangYinZhaoZhang2015}.
Under Gaussian noise, a maximum likelihood method is developed
in \cite{GodoyEtAl2011} to jointly estimate the system parameters
and noise variance. Moreover, \cite{KeZhaoZhang2024} shows that
joint identification of the system parameters, noise mean,
and noise variance requires at least two distinct thresholds
in the considered setting. However, these methods require a parametric model
of the noise distribution and assume that the
distribution remains unchanged over time. This raises a fundamental question: {\it do binary observations
generated by a single fixed threshold still contain sufficient
information for consistent system identification}?

The statistical literature on binary response models provides
an important starting point for addressing this problem.
The maximum-score estimator \cite{Manski1975,Manski1985}
uses the proportion of correctly predicted binary outcomes
as the estimation criterion.
Its cube-root asymptotics and smoothed variants have been
extensively studied \cite{Horowitz1992,KimPollard1990},
with further developments concerning weak dependence
\cite{SeoOtsu2018}, growing parameter dimension
\cite{MukherjeeBanerjeeRitov2021}, and distributed estimation
\cite{ChenJingLiuZhang2024}.
Nonparametric likelihood methods have also been developed
for binary response models with random coefficients
\cite{GuKoenker2022}.

Despite these developments, extending the maximum-score theory
to stochastic FIR systems presents two major challenges.

The first challenge is to establish consistency and convergence
rates under dependent and nonstationary observations.
The classical cube-root theory \cite{KimPollard1990} assumes
i.i.d. observations, and the theory for dependent observations
in \cite{SeoOtsu2018} relies on stationarity and mixing conditions.
For FIR systems of order $p>1$, consecutive regressors share
common inputs even when the scalar inputs are i.i.d.
In addition, the conditional noise distributions considered
here may vary with time and depend on past observations.
Indeed, we show through a counterexample (see
Remark~\ref{rem:fixed-uniform-noise-growth}) that even a unique
conditional noise median at every sampling time is insufficient
to guarantee consistent parameter estimation.
Establishing consistency and convergence rates therefore
requires quantifying the accumulated conditional expected
score gap between different parameters and controlling
the random fluctuations uniformly over the parameter set.

The second challenge concerns both computational complexity
and the requirements of online system identification.
The discontinuity of the empirical score poses substantial
difficulties for global optimization.
In adaptive control and real-time prediction, parameter estimates
are needed during system operation as observations become
available sequentially.
It is therefore desirable to update the parameter estimate
recursively rather than repeatedly solve an optimization problem
involving all past observations.
A fundamental question is whether such a recursive scheme
can retain the consistency and convergence rates of the
original estimator.

To address these two challenges, we make the following
contributions.

\begin{enumerate}[leftmargin=1.5em,labelsep=0.4em]

\item[(i)]
We develop a maximum-score identification method that recovers
the parameter vector from binary observations generated
by a single fixed nonzero threshold.
Our method requires neither the knowledge of noise distributions
used in \cite{GuoZhao2013,WangZhaoZhang2024} nor the time-varying
threshold design in \cite{WangZhaoZhangGuo2022}.
In contrast to the maximum-score theory for independent or
stationary mixing observations \cite{KimPollard1990,SeoOtsu2018},
our analysis accommodates dependent observations and time-varying
conditional noise distributions.
By combining geometric arguments with martingale concentration
inequalities, we derive a quadratic lower bound on the weighted
probability of prediction disagreement and a uniform upper bound
on random fluctuations.
These results establish strong consistency and an almost sure
convergence rate of $O((\log(n+1)/n)^{1/3})$.

\item[(ii)]
Given the discontinuity of the maximum-score objective,
we investigate its computational complexity and prove that
finding a global minimizer is NP-hard when the FIR order is
part of the problem input.
Unlike the batch estimation methods in \cite{Horowitz1992,Manski1985},
we combine CHKS smoothing \cite{QiSunZhou2000} of the discontinuous
objective with the proximal gradient approach to develop a recursive
identification algorithm that avoids global optimization and enables
real-time parameter estimation for prediction and control.
Each update requires only the latest observation and the
previous estimate.
We establish a mean-square error bound of $O(n^{-2/3})$
and an almost sure squared error bound of
$o(n^{-2/3}(\log n)^{1+\varepsilon})$ for any $\varepsilon>0$,
which matches the convergence order of the global maximum-score
estimator up to logarithmic factors.
In a practical application to building thermal systems,
the proposed binary identification algorithm achieves a
prediction accuracy of $98.37\%$ without knowledge of the
noise distribution, outperforming all competing methods
on the test data, including the recursive estimators
\cite{GuoZhao2013,ZhangZhaoGuo2022} assuming Gaussian or
Laplace noise and the ridge least squares method using
continuous output measurements.

\end{enumerate}

\medskip
\noindent{\bf Organization.}
Section~\ref{sec:model} introduces the identification problem
and the maximum-score criterion.
Section~\ref{sec:maximum-score-properties} analyzes the convergence
and computational complexity of the maximum-score estimator.
Section~\ref{sec:smoothing-recursive-estimation} develops a
recursive algorithm based on smoothing and establishes its
convergence rates.
Sections~\ref{sec:practical-application} presents a practical application.
Section~\ref{sec:conclusions} concludes the paper.

\medskip
\noindent{\bf Notation.}
Let $\mathbb{R}^p$ denote the space of $p$-dimensional real vectors.
For a vector $x$, $\|x\|$ and $\|x\|_1$ denote its Euclidean norm
and $\ell_1$ norm, respectively.
For a matrix $A$, $A^\top$ denotes its transpose and $\|A\|$
denotes its spectral norm.
For a symmetric matrix $A$, $\lambda_{\min}(A)$ and
$\lambda_{\max}(A)$ denote its smallest and largest eigenvalues,
respectively.
For symmetric matrices $A$ and $B$, $A\succeq B$ means that
$A-B$ is positive semidefinite.
Let $I_p$ denote the $p$-dimensional identity matrix,
$\mathbf{1}_D$ the indicator function of an event $D$,
and $\Pi_\Theta$ the Euclidean projection onto a nonempty
closed convex set $\Theta$.
The symbols $\mathbb{P}$ and $\mathbb{E}$ denote probability
and expectation, respectively, and a.s. stands for almost surely.
For a positive deterministic sequence $a_n$,
$X_n=O(a_n)$ a.s. means that $|X_n|/a_n$ is bounded a.s.,
and $X_n=o(a_n)$ a.s. means that $X_n/a_n\to 0$ a.s.
as $n\to\infty$.

\section{Problem formulation and the distribution-free criterion}
\label{sec:model}

\subsection{Binary FIR system}

Consider the stochastic FIR system
\begin{equation}
\label{eq:fir-model}
    y_{k+1}=\varphi_k^{\top}\theta+w_{k+1},
    \qquad k=0,1,\ldots,
\end{equation}
where $\theta\in\mathbb{R}^p$ is an unknown constant parameter vector,
$y_{k+1}$ is the system output, and $w_{k+1}$ is the noise.
For the scalar-input FIR system of order $p$, the regressor is
$\varphi_k=(u_k,u_{k-1},\ldots,u_{k-p+1})^{\top}\in\mathbb R^p$.
We consider the case where the output $y_{k+1}$ is not directly
observed and the sensor reports only
\begin{equation}
\label{eq:binary-observation}
    s_{k+1}
    =\mathbf{1}_{\{y_{k+1}\leq C\}}
    =
    \begin{cases}
        1, & y_{k+1}\leq C,\\
        0, & y_{k+1}>C.
    \end{cases}
\end{equation}
Here, $C\in\mathbb R$ is a known, fixed threshold.
Our goal is to identify $\theta$ from the data
$\{(s_{k+1},\varphi_k):k=0,\ldots,n-1\}$ and the threshold $C$.

Let $\Theta\subset\mathbb R^p$ be the feasible parameter
set with $\theta\in\Theta$.
All random variables are defined on a probability space
$(\Omega,\mathcal F,\mathbb P)$ equipped with a filtration
$\{\mathcal F_k\}_{k\geq0}$, where $\mathcal F_k$ represents
the information available up to time $k$, including
past inputs and binary observations.
We first specify the parameter set and the information
structure of the identification problem.

\begin{assumption}[Parameter set]
\label{ass:parameter-set}
The set $\Theta\subset\mathbb{R}^p$ is nonempty and compact.
\end{assumption}

\begin{assumption}[Information structure]
\label{ass:information-structure}
For every $k\geq0$, the regressor $\varphi_k$ is
$\mathcal F_k$-measurable and the binary observation $s_{k+1}$
is $\mathcal F_{k+1}$-measurable.
\end{assumption}

Assumption~\ref{ass:information-structure} ensures that the
regressor $\varphi_k$ is available before observing $s_{k+1}$.
To see how the binary observation depends on the unknown parameter,
let $F_{k+1}(\cdot\mid\mathcal F_k)$ denote a regular conditional
distribution function of $w_{k+1}$ given $\mathcal F_k$, that is,
$F_{k+1}(u\mid\mathcal F_k):=\mathbb P(w_{k+1}\leq u\mid\mathcal F_k)$.
By \eqref{eq:fir-model}, \eqref{eq:binary-observation}, and
Assumption~\ref{ass:information-structure}, the conditional probability
of observing $s_{k+1}=1$ is given by
\begin{equation}
\label{eq:eta-k}
    \eta_k
    :=\mathbb P(s_{k+1}=1\mid\mathcal F_k)
    =F_{k+1}\bigl(C-\varphi_k^{\top}\theta\mid\mathcal F_k\bigr)
    \qquad \mathrm{a.s.}
\end{equation}

When the conditional noise distributions are known,
\eqref{eq:eta-k} provides a basis for parameter estimation in binary
response models \cite{CaiGuoMa2023} and binary system identification
\cite{WangZhangYin2003}.
Here, however, the conditional noise distributions are unknown and
may vary with time and depend on past information.
For $p>1$, consecutive FIR regressors also share common inputs, even
when the scalar inputs are independent and identically distributed.
The binary observations may therefore be dependent and nonstationary.
Our task is therefore to construct an estimation criterion directly
from the available data without evaluating \eqref{eq:eta-k}.

\subsection{Maximum-score criterion}
\label{subsec:maximum_score}
The unobserved output $\!y_{k+1}$ prevents us from evaluating
an output-error least-squares criterion, and the unknown distributions
in \eqref{eq:eta-k} prevent us from directly evaluating the conditional
likelihood. However, the available regressor and threshold still allow
us to predict a binary value for any candidate parameter $\beta\in\Theta$
using the noise-free model. We define this prediction as
$g_k(\beta):=\mathbf{1}_{\{\varphi_k^\top\beta\leq C\}}$.
By Assumption~\ref{ass:information-structure}, $g_k(\beta)$ is
$\mathcal F_k$-measurable for each fixed $\beta\in\Theta$.
Comparing the prediction with the observation $s_{k+1}$ gives the score
\begin{equation}
\label{eq:single-score}
\begin{aligned}
    \ell_{k+1}(\beta)
    :=\mathbf{1}_{\{s_{k+1}=g_k(\beta)\}}=s_{k+1}g_k(\beta)
      +(1-s_{k+1})(1-g_k(\beta)).
\end{aligned}
\end{equation}
The proportion of correctly predicted binary observations
among the first $n$ samples is thus
\begin{equation}
\label{eq:J-n}
    J_n(\beta)
    :=\frac1n\sum_{k=0}^{n-1}\ell_{k+1}(\beta),
    \qquad \beta\in\Theta.
\end{equation}
For the subsequent optimization analysis, we also write the
criterion in its equivalent minimization form:
\begin{equation}
\label{eq:F-n-zero}
\begin{aligned}
    F_n^0(\beta)
    :=-J_n(\beta)=\frac1n\sum_{k=0}^{n-1}
      \left[(1-2s_{k+1})g_k(\beta)+s_{k+1}-1\right].
\end{aligned}
\end{equation}
The maximum-score estimator is then defined as
any solution of
\begin{equation}
\label{eq:original-estimator}
\begin{aligned}
    \widehat\theta_n^0
    \in\operatorname*{arg\,max}_{\beta\in\Theta}J_n(\beta)
    =\operatorname*{arg\,min}_{\beta\in\Theta}F_n^0(\beta).
\end{aligned}
\end{equation}
Although $J_n$ may be discontinuous, a maximizer exists
for every sample since $\Theta$ is nonempty and $J_n$ takes values
in the finite set $\{0,1/n,\ldots,1\}$. All maximizers are bounded
by the compactness of $\Theta$.

The estimator in \eqref{eq:original-estimator} requires
no knowledge of the conditional noise distributions. It remains to
explain why maximizing the proportion of correct binary predictions
can lead to the identification of the true parameter $\theta$.

\subsection{Conditional optimality and identifiability}
\label{subsec:conditional_optimality}

We first examine the expected score at a single sampling
time. By \eqref{eq:eta-k}, \eqref{eq:single-score}, and the
$\mathcal F_k$-measurability of $g_k(\beta)$ for a fixed $\beta\in\Theta$,
we have
\begin{equation}
\label{eq:conditional-score}
\begin{aligned}
    \mathbb E[\ell_{k+1}(\beta)\mid\mathcal F_k]
    &=\eta_k g_k(\beta)+(1-\eta_k)(1-g_k(\beta))\\
    &=1-\eta_k+(2\eta_k-1)g_k(\beta).
\end{aligned}
\end{equation}
Thus, the conditional expected scores of predicting
$1$ and $0$ are $\eta_k$ and $1-\eta_k$, respectively.
The optimal binary prediction is therefore given by
\begin{equation}
\label{eq:optimal-binary-prediction}
\begin{aligned}
    \operatorname*{arg\,max}_{a\in\{0,1\}}
      \left\{\eta_k a+(1-\eta_k)(1-a)\right\}=
    \begin{cases}
        \{1\},   & \eta_k>1/2,\\
        \{0,1\}, & \eta_k=1/2,\\
        \{0\},   & \eta_k<1/2.
    \end{cases}
\end{aligned}
\end{equation}
To relate the optimal prediction in
\eqref{eq:optimal-binary-prediction} to $g_k(\theta)$,
we need to relate the sign of $2\eta_k-1$ to that of
$C-\varphi_k^\top\theta$. In view of \eqref{eq:eta-k},
this motivates the following assumption on the conditional
noise distributions.

\begin{assumption}[Conditional median]
\label{ass:conditional-median}
For every $k\geq0$, almost surely, the conditional
distribution function of $w_{k+1}$ given $\mathcal F_k$ satisfies
$F_{k+1}(u\mid\mathcal F_k)<1/2$ for all $u<0$,
$F_{k+1}(0\mid\mathcal F_k)=1/2$, and
$F_{k+1}(u\mid\mathcal F_k)>1/2$ for all $u>0$.
\end{assumption}

\begin{remark}
\label{rem:conditional-median-normalization}
Assumption~\ref{ass:conditional-median} fixes the
conditional median at zero without specifying the form of the
conditional noise distributions. It does not require symmetry
or a zero mean, and zero is the unique conditional median.
\end{remark}

To relate the empirical score $J_n(\beta)$ to the
conditional expected scores at different sampling times, define
\begin{align}
    \overline J_n(\beta)
    :=\frac1n\sum_{k=0}^{n-1}
      \mathbb E[\ell_{k+1}(\beta)\mid\mathcal F_k]
      =\frac1n\sum_{k=0}^{n-1}
      \bigl[1-\eta_k+(2\eta_k-1)g_k(\beta)\bigr].
      \label{eq:conditional-average-score}
\end{align}
Unlike a fixed population criterion, $\overline J_n(\beta)$
may be random because the regressors and the conditional noise
distributions can depend on past observations.
The following proposition shows that $\theta$ maximizes this
criterion and quantifies its score advantage over any candidate
parameter $\beta\in\Theta$.

\begin{proposition}
\label{prop:conditional-score-optimality}
Suppose Assumptions~\ref{ass:information-structure} and
\ref{ass:conditional-median} hold.
Then, on an event of probability one, for all $n\geq1$
and $\beta\in\Theta$,
\begin{equation}
\label{eq:conditional-average-score-gap}
\begin{aligned}
    \overline J_n(\theta)-\overline J_n(\beta)
    =\frac1n\sum_{k=0}^{n-1}
      |2\eta_k-1|\,
      \mathbf{1}_{\{g_k(\beta)\neq g_k(\theta)\}}
      \geq0.
\end{aligned}
\end{equation}
In particular, $\theta\in\operatorname*{arg\,max}_{\beta\in\Theta}
\overline J_n(\beta)$ a.s.
\end{proposition}

\begin{proof}
By \eqref{eq:eta-k} and
Assumption~\ref{ass:conditional-median},
\begin{equation}
\label{eq:eta-margin-sign}
    \operatorname{sign}(2\eta_k-1)
    =\operatorname{sign}(C-\varphi_k^{\top}\theta)
    \qquad\text{a.s.}
\end{equation}
Hence, $g_k(\theta)=1$ when $\eta_k>1/2$,
and $g_k(\theta)=0$ when $\eta_k<1/2$.
When $\eta_k=1/2$, both predictions have
the same conditional expected score.
By \eqref{eq:optimal-binary-prediction},
$g_k(\theta)\in\arg\max_{a\in\{0,1\}}
\mathbb P(s_{k+1}=a\mid\mathcal F_k)$ a.s.

For any $\beta\in\Theta$, it follows from
\eqref{eq:conditional-score}, \eqref{eq:eta-margin-sign},
and the definition of $g_k(\theta)$ that
$\mathbb E[\ell_{k+1}(\theta)-\ell_{k+1}(\beta)\mid\mathcal F_k]
=(2\eta_k-1)(g_k(\theta)-g_k(\beta))
=|2\eta_k-1|\mathbf{1}_{\{g_k(\beta)\neq g_k(\theta)\}}
\geq 0$ a.s.
Using the explicit version in \eqref{eq:conditional-average-score},
this identity holds simultaneously for all $\beta\in\Theta$
on the probability-one event on which \eqref{eq:eta-margin-sign}
holds for every $k\geq0$.
Averaging over $k=0,\ldots,n-1$ gives
\eqref{eq:conditional-average-score-gap},
which completes the proof.
\end{proof}

Proposition~\ref{prop:conditional-score-optimality} gives
an exact expression for the conditional expected score gap, but does
not imply that $\theta$ is its unique maximizer.
In particular, if two parameters always give the same binary
predictions, the criterion cannot distinguish them. The threshold
$C$ plays an important role in this regard.

\begin{remark}[Scale identifiability]
\label{rem:scale-identifiability}
If $C=0$, then $g_k(a\theta)=g_k(\theta)$ for every $a>0$
such that $a\theta\in\Theta$.
Thus, the maximum-score criterion assigns the same score
to $\theta$ and its feasible positive scalar multiples.
A nonzero threshold can remove this scale invariance:
for $\theta\ne0$ and $a>0$ with $a\ne1$, the hyperplanes
$x^\top\theta=C$ and $x^\top(a\theta)=C$ are distinct.
Whether the corresponding predictions differ on the regressor
support depends on the distribution of the regressors.
\end{remark}

Even when $g_k(\beta)\ne g_k(\theta)$, the weight
$|2\eta_k-1|$ in \eqref{eq:conditional-average-score-gap} may be
arbitrarily small. To establish consistency and convergence rates
of $\widehat\theta_n^0$, we therefore need to quantify the
conditional expected score gap between $\beta$ and $\theta$ and
control the random fluctuations of the empirical score.
These are the two main tasks of the convergence analysis in the
next section.

\section{Convergence of the maximum-score estimator}
\label{sec:maximum-score-properties}

We now establish strong consistency and an almost sure
error bound for the estimator \eqref{eq:original-estimator}.
Let $r_n=\|\widehat\theta_n^0-\theta\|$.
Since $\widehat\theta_n^0$ maximizes $J_n$, we have
\[
0\geq n[J_n(\theta)-J_n(\widehat\theta_n^0)]
=\sum_{k=0}^{n-1}(2s_{k+1}-1)
[g_k(\theta)-g_k(\widehat\theta_n^0)].
\]
Therefore, if $J_n(\theta)>J_n(\beta)$ for all
$\beta\in\Theta$ satisfying $\|\beta-\theta\|>\varepsilon_n$,
then $r_n\leq\varepsilon_n$.
This motivates our analysis of the score difference
$J_n(\theta)-J_n(\beta)$ in terms of $\|\beta-\theta\|$.

Recall that
$\eta_k=F_{k+1}(C-\varphi_k^\top\theta\mid\mathcal F_k)$.
For any $\beta\in\Theta$, we use the following conditional
expected score
\begin{equation}
\label{eq:fixed-conditional-score-version}
\overline J_n(\beta)
=\frac1n\sum_{k=0}^{n-1}
\bigl[1-\eta_k+(2\eta_k-1)g_k(\beta)\bigr].
\end{equation}
Since $\ell_{k+1}(\beta)
=1-s_{k+1}+(2s_{k+1}-1)g_k(\beta)$,
we have
\begin{align}
n[J_n(\theta)-J_n(\beta)]
&=\sum_{k=0}^{n-1}(2\eta_k-1)
[g_k(\theta)-g_k(\beta)]+2\sum_{k=0}^{n-1}(s_{k+1}-\eta_k)
[g_k(\theta)-g_k(\beta)]\nonumber\\
&=n[\overline J_n(\theta)-\overline J_n(\beta)]
+2\sum_{k=0}^{n-1}(s_{k+1}-\eta_k)
[g_k(\theta)-g_k(\beta)].\label{eq:fixed-score-decomposition}
\end{align}
By \eqref{eq:conditional-average-score-gap}, the first term
$n[\overline J_n(\theta)-\overline J_n(\beta)]$ equals
$\sum_{k=0}^{n-1}|2\eta_k-1|
\mathbf1_{\{g_k(\beta)\neq g_k(\theta)\}}$.
To bound this term from below, we seek a lower bound on
$|2\eta_k-1|$ in terms of $|C-\varphi_k^\top\theta|$.
The second term in \eqref{eq:fixed-score-decomposition}
is a martingale whose predictable quadratic variation
can be bounded by the number of indices at which
$g_k(\beta)\neq g_k(\theta)$.
These observations motivate the following definitions.
\begin{equation}
\label{eq:fixed-score-processes}
\left\{
\begin{aligned}
H_n(\beta)
&:=\sum_{k=0}^{n-1}|C-\varphi_k^\top\theta|\,
\mathbf1_{\{g_k(\beta)\neq g_k(\theta)\}},\quad
N_n(\beta):=\sum_{k=0}^{n-1}
\mathbf1_{\{g_k(\beta)\neq g_k(\theta)\}},\\
M_n(\beta)
&:=2\sum_{k=0}^{n-1}(s_{k+1}-\eta_k)
[g_k(\theta)-g_k(\beta)].
\end{aligned}
\right.
\end{equation}

For the statistical analysis in this section,
we still suppose that Assumptions~\ref{ass:parameter-set}--
\ref{ass:conditional-median} hold.
The conditional optimality of the true parameter $\theta$
established in Proposition~\ref{prop:conditional-score-optimality}
alone is not sufficient to ensure consistency.
Indeed, \eqref{eq:conditional-average-score-gap} shows that
even when $g_k(\beta)\neq g_k(\theta)$, the difference
$|2\eta_k-1|$ between their conditional expected scores
may be arbitrarily small.
This motivates a uniform growth condition on the conditional
noise distribution functions to quantify this difference
in terms of $|C-\varphi_k^\top\theta|$.
Moreover, even if $\beta$ is far from $\theta$, their
predictions may still coincide if the inputs and the threshold
are not suitably chosen.
We therefore impose additional conditions on the input
distribution and the threshold to distinguish different
parameters and control the random fluctuations $M_n(\beta)$.
These considerations lead to the following assumption.

\begin{assumption}[Random inputs]
\label{ass:fixed-threshold-random-input}
The following conditions hold.
\begin{enumerate}
\item[\textnormal{(A1)}]
The inputs $\{u_k:k\geq-p+1\}$ are independent and identically
distributed and are independent of the noise process
$\{w_{k+1}:k\geq0\}$. Their common density $f_u$ is supported
on $[-U,U]$, where $U>0$, and satisfies
$\underline f\leq f_u(u)\leq\overline f$ for a.e.
$u\in(-U,U)$, where
$0<\underline f\leq\overline f<\infty$.

\item[\textnormal{(A2)}]
The threshold satisfies $0<|C|<U\|\theta\|_1$.

\item[\textnormal{(A3)}]
There exist constants $c_F,t_0>0$ such that
$
|2F_{k+1}(t\mid\mathcal F_k)-1|
\geq c_F|t|,
\ \forall k\geq0,\ \forall |t|\leq t_0,
\ \text{\rm a.s.}
$
\end{enumerate}
\end{assumption}

Under (A1), set $L=\sqrt{p}\,U$ and
$B=|C|+L\sup_{\beta\in\Theta}\|\beta\|$.
Then $\|\varphi_k\|\leq L$ and
$|C-\varphi_k^\top\beta|\leq B$ for all
$\beta\in\Theta$, a.s.
By (A3), Assumption~\ref{ass:conditional-median}, and
the monotonicity of distribution functions, we have
$|2F_{k+1}(t\mid\mathcal F_k)-1|
\geq c_F\min\{|t|,t_0\}$ for all $t\in\mathbb R$, a.s.
Since $\min\{|t|,t_0\}\geq\min\{1,t_0/B\}|t|$
for $|t|\leq B$, we obtain
\begin{equation}
\label{eq:fixed-uniform-noise-growth}
|2F_{k+1}(t\mid\mathcal F_k)-1|
\geq K_F|t|,
\quad |t|\leq B,\quad \text{a.s.},
\end{equation}
where $K_F=c_F\min\{1,t_0/B\}>0$.

Applying \eqref{eq:fixed-uniform-noise-growth} at
$t=C-\varphi_k^\top\theta$ in
\eqref{eq:conditional-average-score-gap}, we obtain,
a.s. for all $\beta\in\Theta$,
\begin{equation}
\label{eq:fixed-score-drift-lower}
\begin{aligned}
n[\overline J_n(\theta)-\overline J_n(\beta)]
=\sum_{k=0}^{n-1}|2\eta_k-1|
\mathbf1_{\{g_k(\beta)\neq g_k(\theta)\}}
\geq K_F H_n(\beta).
\end{aligned}
\end{equation}

By \eqref{eq:fixed-score-drift-lower}, we need a lower
bound on $H_n(\beta)$. Since
$
H_n(\beta)\geq
\mathbb EH_n(\beta)
-|H_n(\beta)-\mathbb EH_n(\beta)|,
$
it suffices to establish a lower bound on
$\mathbb EH_n(\beta)$ and an upper bound on
$|H_n(\beta)-\mathbb EH_n(\beta)|$.
Under (A1), let $\Phi$ have the common distribution
of the regressors, with density
$\prod_{j=1}^p f_u(x_j)$ on $[-U,U]^p$.
To express $\mathbb EH_n(\beta)$ and $\mathbb EN_n(\beta)$
in terms of this distribution, we define
\begin{equation}
\label{eq:fixed-design-functions}
\left\{
\begin{aligned}
g(\beta,x)
&:=\mathbf1_{\{x^\top\beta\leq C\}},\quad
D(\beta,\gamma):=\mathbb P\{g(\beta,\Phi)\neq g(\gamma,\Phi)\},\\
Q(\beta)
&:=\mathbb E\!\left[
|C-\Phi^\top\theta|\,
\mathbf1_{\{g(\beta,\Phi)\neq g(\theta,\Phi)\}}
\right].
\end{aligned}
\right.
\end{equation}

For each fixed $\beta\in\Theta$, we have
$\mathbb EH_n(\beta)=nQ(\beta)$ and
$\mathbb EN_n(\beta)=nD(\beta,\theta)$.
Combining \eqref{eq:fixed-score-decomposition} and
\eqref{eq:fixed-score-drift-lower}, we obtain
\begin{equation}
\label{eq:fixed-score-comparison}
\begin{aligned}
n[J_n(\theta)-J_n(\beta)]
&\geq K_F H_n(\beta)+M_n(\beta)\\
&\geq K_F nQ(\beta)
-K_F|H_n(\beta)-nQ(\beta)|-|M_n(\beta)|.
\end{aligned}
\end{equation}
Since $J_n(\widehat\theta_n^0)\geq J_n(\theta)$,
taking $\beta=\widehat\theta_n^0$ in
\eqref{eq:fixed-score-comparison} gives
\[
\underbrace{K_F nQ(\widehat\theta_n^0)}
_{\text{score separation}}
\leq
\underbrace{K_F|H_n(\widehat\theta_n^0)
-nQ(\widehat\theta_n^0)|
+|M_n(\widehat\theta_n^0)|}
_{\text{random fluctuations}}.
\]
Therefore, to bound the estimation error
$\|\widehat\theta_n^0-\theta\|$, we need a lower bound
on $Q(\beta)$ in terms of $\|\beta-\theta\|$ and an
upper bound on
$|H_n(\beta)-nQ(\beta)|+|M_n(\beta)|$
that holds uniformly over $\beta\in\Theta$.
We establish these two bounds in the following two
subsections and then combine them to derive the
convergence rate of $\widehat\theta_n^0$. The logic of the remaining analysis is summarized below.

\par\vspace{3pt}
{\centering
\begin{tikzpicture}[
  scale=0.88,
  transform shape,
  >=Stealth,
  font=\footnotesize,
  line width=0.4pt,
  box/.style={
    draw,
    align=center,
    inner sep=3pt,
    text width=4.6cm,
    minimum height=1.1cm
  }
]

\node[box] (L1) at (-2.8,0)
{\textbf{Lemma~\ref{lem:fixed-design-geometry}} \\[2pt]
A quadratic lower bound on \\$Q(\beta)$};

\node[box] (L2) at (2.8,0)
{\textbf{Lemma~\ref{lem:fixed-uniform-score-bounds}}\\[2pt]
A uniform upper bound on \\
$|M_n(\beta)|+|H_n(\beta)-nQ(\beta)|$};

\node[box] (T) at (0,-1.4)
{\textbf{Theorem~\ref{thm:fixed-threshold-maximum-score}}\\[2pt]
Error bound on $\|\widehat\theta_n^0-\theta\|$};

\draw (L1.east) -- (L2.west);
\draw[->] (0,0) -- (T.north);

\end{tikzpicture}
\par}
\vspace{3pt}

We end this subsection with a few remarks on
Assumption~\ref{ass:fixed-threshold-random-input}.

\begin{remark}[Input and threshold conditions]
\label{rem:fixed-threshold-input-meaning}
Condition~(A1) includes uniform inputs and other i.i.d.
inputs with densities bounded above and away from zero
on $[-U,U]$.
Random inputs are commonly used in system identification
\cite{ChenZhao2010,You2015,LeongWeyerNair2021}.
For $p\geq2$, successive FIR regressors are dependent
because they share inputs.
Condition~(A2) ensures that the true prediction boundary
$\{x:x^\top\theta=C\}$ intersects the interior of the
input support, so both predictions occur with positive
probability.
The nonzero threshold also removes the positive scale
invariance of the prediction rule: when $C=0$,
$\theta$ and $a\theta$ ($a>0$) give the same predictions.
\end{remark}

\begin{remark}[Noise condition]
\label{rem:fixed-uniform-noise-growth}
Condition~(A3) provides a quantitative lower bound on the
conditional expected score difference when
$g_k(\beta)\neq g_k(\theta)$.
It holds for many common noise distributions. For example,
if the conditional density satisfies
$f_{w,k+1}(u\mid\mathcal F_k)\geq c>0$
for all $k\geq0$ and $|u|\leq t_0$, a.s., then
$
|2F_{k+1}(t\mid\mathcal F_k)-1|
=2\left|\int_0^t f_{w,k+1}(u\mid\mathcal F_k)\,du\right|
\geq 2c|t|,\ |t|\leq t_0.
$
Thus, (A3) holds with $c_F=2c$.
Examples include Gaussian, Laplace, logistic, and Cauchy
noise with zero conditional median and scale parameters
bounded above and away from zero.

Without (A3), strong consistency may fail even under
Assumption~\ref{ass:conditional-median}.
Let $p=1$, $U=1$, $C=1/2$, $\Theta=[1,2]$,
and let the inputs be i.i.d. uniform on $[-1,1]$.
Let the noises be independent of each other and of the inputs,
with $w_{k+1}$ having distribution
$\frac{1-\varepsilon_k}{2}\delta_{-3}
+\frac{1-\varepsilon_k}{2}\delta_3
+\varepsilon_k\operatorname{Unif}[-3,3]$,
where $\varepsilon_k=2^{-k-2}$, $\delta_x$ denotes the point
mass at $x$, and $\operatorname{Unif}[-3,3]$ denotes the
uniform distribution on $[-3,3]$.
With $\mathcal F_k=\sigma(u_0,\ldots,u_k,w_1,\ldots,w_k)$,
we have $F_{k+1}(t\mid\mathcal F_k)=1/2+\varepsilon_k t/6$
for $|t|<3$.
Thus, Assumption~\ref{ass:conditional-median} holds,
but (A3) fails since
$|2F_{k+1}(t\mid\mathcal F_k)-1|=\varepsilon_k|t|/3$
and $\varepsilon_k\to0$.
By the union bound,
$\mathbb P(w_{k+1}\in\{-3,3\}\text{ for all }k\geq0)
\geq1-\sum_{k=0}^{\infty}\varepsilon_k=1/2$.
On this event,
$\mathbf1_{\{\beta u_k+w_{k+1}\leq C\}}
=\mathbf1_{\{w_{k+1}=-3\}}$
for all $\beta\in\Theta$ and $k\geq0$.
Hence, under the same input and noise sequences, any two
distinct parameters in $\Theta$ generate identical observations
on an event of positive probability.
No estimator based on these observations can be strongly
consistent for both parameters.
\end{remark}

\subsection{A quadratic lower bound on \texorpdfstring{$Q(\beta)$}{Q(\beta)}}
\label{subsec:fixed-input-identification}

We first establish the lower bound on $Q(\beta)$ required
in \eqref{eq:fixed-score-comparison}.
The following lemma gives a quadratic lower bound on
$Q(\beta)$ in terms of $\|\beta-\theta\|$, together with
two probability bounds that will be used in the next
subsection to control the random fluctuations.

\begin{lemma}
\label{lem:fixed-design-geometry}
Under Assumption \ref{ass:fixed-threshold-random-input} \textnormal{(A1)--(A2)}, there exist constants
$\overline K,\kappa>0$ such that, for all
$0<t\leq |C|/2$ and $\beta,\gamma\in\Theta$,
\begin{align}
&\sup_{\beta\in\Theta}
\mathbb P\{|C-\Phi^\top\beta|\leq t\}
\leq \overline Kt,
\label{eq:fixed-slab-bound}\\
&D(\beta,\gamma)\leq \overline K\|\beta-\gamma\|,
\label{eq:fixed-disagreement-bound}\\
&Q(\beta)\geq\kappa\|\beta-\theta\|^2.
\label{eq:fixed-quadratic-separation}
\end{align}
\end{lemma}

\begin{remark}
\label{rem:fixed-design-geometry}
The quantity $Q(\beta)$ measures how far $\beta$ is
from $\theta$ through their binary predictions.
Indeed, whenever $g(\beta,\Phi)\neq g(\theta,\Phi)$,
we have $|C-\Phi^\top\theta|\leq
|\Phi^\top(\beta-\theta)|\leq L\|\beta-\theta\|$.
It follows from \eqref{eq:fixed-disagreement-bound} and
\eqref{eq:fixed-quadratic-separation} that
$
\kappa\|\beta-\theta\|^2
\leq Q(\beta)
\leq L\overline K\|\beta-\theta\|^2.
$
Thus, $Q(\beta)$ is equivalent to the squared Euclidean
distance between $\beta$ and $\theta$ up to constant factors.
This allows us to study the parameter estimation error
through the weighted prediction disagreement $Q(\beta)$.
The bounds in \eqref{eq:fixed-slab-bound} and
\eqref{eq:fixed-disagreement-bound} will be used to
control the random fluctuations uniformly over $\Theta$
in the next subsection.
\end{remark}

\begin{proof}
We first prove \eqref{eq:fixed-slab-bound}.
Suppose the set
$\{x:|C-x^\top\beta|\leq t\}$ intersects
$[-U,U]^p$, where $t\leq|C|/2$.
Since $\|x\|\leq L$, we have
$L\|\beta\|\geq|C|/2$.
Hence, by the pigeonhole principle, there exists
$j\in\{1,\ldots,p\}$ such that
$
|\beta_j|\geq\frac{|C|}{2L\sqrt p}.
$
Conditioning on the other components of $\Phi$,
the event $\{\omega:|C-\Phi^\top\beta|\leq t\}$ is equivalent to
$
\left\{\omega:\left|
\Phi_j-
\frac{C-\sum_{i\neq j}\beta_i\Phi_i}{\beta_j}
\right|
\leq\frac{t}{|\beta_j|}\right\}.
$
Since $\Phi_j$ is independent of the other
components and its density is bounded by
$\overline f$, the conditional probability
of this event is at most
$2\overline f t/|\beta_j|$.
Taking expectations and using the lower bound
on $|\beta_j|$, we obtain
\[
\begin{aligned}
\mathbb P\{|C-\Phi^\top\beta|\leq t\}=\mathbb E\!\left[
\mathbb P\left(
|C-\Phi^\top\beta|\leq t
\,\middle|\,(\Phi_i)_{i\neq j}
\right)\right]\leq\frac{2\overline f t}{|\beta_j|}
\leq\frac{4\overline f L\sqrt p}{|C|}t.
\end{aligned}
\]

We next prove \eqref{eq:fixed-disagreement-bound}.
If $g(\beta,\Phi)\neq g(\gamma,\Phi)$,
then $C$ lies between $\Phi^\top\beta$
and $\Phi^\top\gamma$. Hence,
$
|C-\Phi^\top\gamma|
\leq|\Phi^\top(\beta-\gamma)|
\leq L\|\beta-\gamma\|,
$
which implies
$
D(\beta,\gamma)
\leq\mathbb P\{
|C-\Phi^\top\gamma|
\leq L\|\beta-\gamma\|
\}.
$
If $L\|\beta-\gamma\|\leq |C|/2$,
\eqref{eq:fixed-slab-bound} gives
$
D(\beta,\gamma)
\leq\frac{4\overline f L^2\sqrt p}{|C|}
\|\beta-\gamma\|.
$
Otherwise,
$
D(\beta,\gamma)\!\leq\!1
\!\leq\!\frac{2L}{|C|}\|\beta\!-\!\gamma\|.
$
Thus \eqref{eq:fixed-slab-bound} and
\eqref{eq:fixed-disagreement-bound} hold with
$
\overline K=
\max\{
\frac{4\overline f L\sqrt p}{|C|},
\frac{4\overline f L^2\sqrt p}{|C|},
\frac{2L}{|C|}
\}.
$

Finally, to prove \eqref{eq:fixed-quadratic-separation},
note that the indicators in $Q(\beta)$ and $Q(\gamma)$
can differ only when
$g(\beta,\Phi)\neq g(\gamma,\Phi)$.
Since $|C-\Phi^\top\theta|\leq B$, we obtain
\begin{equation}
\label{eq:fixed-Q-continuity}
\begin{aligned}
|Q(\beta)-Q(\gamma)|\leq B D(\beta,\gamma)\leq B\overline K\|\beta-\gamma\|.
\end{aligned}
\end{equation}
Thus $Q$ is Lipschitz continuous on $\Theta$.

We now consider a small neighborhood
of the true prediction boundary. By (A2), there exists $x_0\in(-U,U)^p$
such that $x_0^\top\theta=C$.
Set $e_\theta=\theta/\|\theta\|$.
Choose $\rho>0$ sufficiently small so that
$
\{x+s e_\theta:x\in\mathcal D,\ |s|\leq\rho\}
\subset(-U,U)^p,
$
where
$
\mathcal D
=\{x_0+z:z^\top\theta=0,\ \|z\|\leq\rho\}.
$
For $\beta$ sufficiently close to $\theta$,
we can have $\beta^\top e_\theta\geq\|\theta\|/2$.
Along each line $x+s e_\theta$, $x\in\mathcal D$,
the true and candidate prediction boundaries
occur at $s=0$ and
$
s_\beta(x)
=-\frac{x^\top(\beta-\theta)}
        {\beta^\top e_\theta},
$
respectively.
Since $\|x\|\leq L$, we have
$
|s_\beta(x)|
\leq\frac{2L}{\|\theta\|}\|\beta-\theta\|.
$
Thus, for $\beta$ sufficiently close to $\theta$,
$|s_\beta(x)|\leq\rho$, and the two predictions
differ for $s$ strictly between $0$ and $s_\beta(x)$.
The geometry for $p=2$ is illustrated below.

\par\vspace{4pt}
{\centering
\includegraphics[width=0.5\columnwidth]
{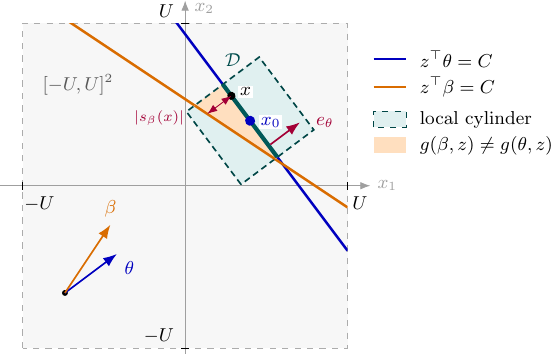}
\par}
\vspace{4pt}

Since
$|C-\theta^\top(x+s e_\theta)|=\|\theta\||s|$,
the change of variables $z=x+s e_\theta$,
whose Jacobian is one, together with
Fubini's theorem \cite[Theorem~1.7.2]{Durrett2019}
and the density lower bound in (A1), gives

\vspace{-6pt}
\begin{equation}
\label{eq:fixed-cylinder-integral}
\scalebox{0.98}{$\displaystyle
\begin{aligned}
Q(\beta)\geq \underline f^{\,p}\|\theta\|
\int_{\mathcal D}
\int_{\min\{0,s_\beta(x)\}}^{\max\{0,s_\beta(x)\}}
|s|\,ds\,d\sigma(x)=\frac{\underline f^{\,p}\|\theta\|}
        {2(\beta^\top e_\theta)^2}
\int_{\mathcal D}
|x^\top(\beta-\theta)|^2\,d\sigma(x),
\end{aligned}
$}
\end{equation}
\vspace{-6pt}

\noindent where $\sigma$ denotes the $(p-1)$-dimensional
surface measure on $\mathcal D$.
For $p=1$, $\mathcal D=\{x_0\}$, and the integral
reduces to evaluation at $x_0$.

Let
$M=\int_{\mathcal D}xx^\top\,d\sigma(x)$.
If $v^\top Mv=0$, then
$v^\top x=0$ for all $x\in\mathcal D$.
By the definition of $\mathcal D$,
$v$ must be parallel to $\theta$.
Since $x_0^\top\theta=C\neq0$, we obtain
$v=0$. Thus $M$ is positive definite.
It follows from \eqref{eq:fixed-cylinder-integral}
that, for some $\kappa_0>0$,
$
Q(\beta)\geq\kappa_0\|\beta-\theta\|^2
$
whenever $\beta$ is sufficiently close to $\theta$.

Moreover, $Q(\beta)>0$ for every $\beta\in\Theta$ with
$\beta\neq\theta$. Suppose that $Q(\beta)=0$.
If $x^\top\beta\neq C$ for some $x\in\mathcal D$,
then, by continuity, the prediction $g(\beta,\cdot)$
is constant in a sufficiently small neighborhood of $x$
contained in $(-U,U)^p$.
Since $x^\top\theta=C$ and $\theta\neq0$, this neighborhood
contains points on both sides of the true prediction boundary.
Thus, the two predictions differ on an open set of positive
probability on which $|C-z^\top\theta|>0$, contradicting
$Q(\beta)=0$. Therefore, $x^\top\beta=C$ for every
$x\in\mathcal D$. Since $x^\top\theta=C$ on $\mathcal D$,
we have $x^\top(\beta-\theta)=0$ for all $x\in\mathcal D$.
The positive definiteness of $M$ then gives $\beta=\theta$,
a contradiction.

Finally, since $Q$ is continuous and
$Q(\beta)>0$ for $\beta\neq\theta$,
it has a positive minimum on the compact
subset of $\Theta$ outside a neighborhood
of $\theta$, if this subset is nonempty.
Since $\Theta$ is bounded, this gives
a quadratic lower bound away from $\theta$.
Together with the local bound, we obtain
\eqref{eq:fixed-quadratic-separation}
for all $\beta\in\Theta$.
\end{proof}

\subsection{A uniform upper bound on random fluctuations}
\label{subsec:fixed-uniform-score-bounds}

Having established the quadratic lower bound on $Q(\beta)$
in \eqref{eq:fixed-quadratic-separation}, we now turn to
the random fluctuations
$|H_n(\beta)-nQ(\beta)|+|M_n(\beta)|$
in \eqref{eq:fixed-score-comparison}.

For each fixed $\beta\in\Theta$,
$g_k(\theta)-g_k(\beta)$ is
$\mathcal F_k$-measurable.
Since
$\mathbb E[s_{k+1}-\eta_k\mid\mathcal F_k]=0$,
$\{M_n(\beta),\mathcal F_n\}$ is a martingale.
Its predictable quadratic variation satisfies
\begin{equation}
\label{eq:fixed-martingale-variation}
\begin{aligned}
V_n(\beta)
=4\sum_{k=0}^{n-1}\eta_k(1-\eta_k)
\mathbf1_{\{g_k(\beta)\neq g_k(\theta)\}}
\leq N_n(\beta).
\end{aligned}
\end{equation}
This allows us to control $M_n(\beta)$ through
the disagreement count $N_n(\beta)$.
Using the probability bounds
\eqref{eq:fixed-slab-bound} and
\eqref{eq:fixed-disagreement-bound}
in Lemma~\ref{lem:fixed-design-geometry},
we establish the following result.

\begin{lemma}[Uniform bound on random fluctuations]
\label{lem:fixed-uniform-score-bounds}
Under Assumption~\ref{ass:fixed-threshold-random-input},
the following bound holds uniformly over $\beta\in\Theta$:
\begin{equation}
\label{eq:fixed-uniform-score-bound}
\begin{aligned}
|M_n(\beta)|+|H_n(\beta)-nQ(\beta)|=O\left\{
\sqrt{n\|\beta-\theta\|\log(n+1)}
+\log(n+1)\right\},\ {\rm a.s}.
\end{aligned}
\end{equation}
\end{lemma}

\begin{remark}
\label{rem:fixed-uniform-score-bounds}
The upper bound in \eqref{eq:fixed-uniform-score-bound}
decreases as $\beta$ approaches $\theta$ and holds
simultaneously for all $\beta\in\Theta$ on an event
of probability one. This uniformity allows us to
apply the bound to the data-dependent estimator
$\widehat\theta_n^0$.
\end{remark}

\begin{proof}
The main idea of the proof is illustrated below.

\begin{center}
\includegraphics[width=0.9\linewidth]
{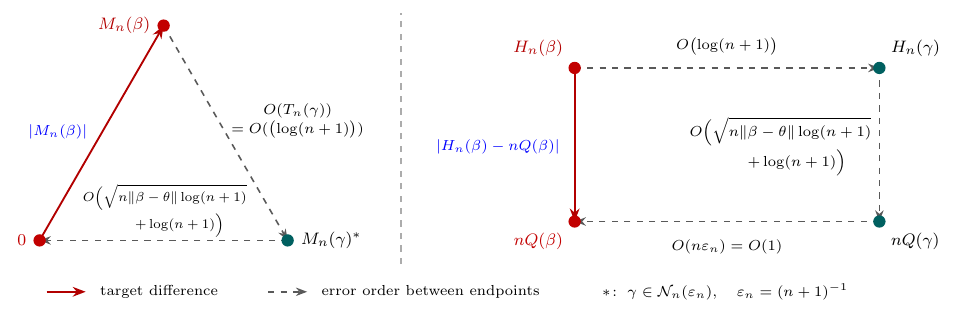}
\end{center}

We divide the proof into four steps.
Throughout the proof, $K>0$ denotes a deterministic
constant that may change from line to line.

\noindent\textit{Step 1.}
We first bound $N_n(\gamma)$ and
$H_n(\gamma)-nQ(\gamma)$ for fixed $\gamma\in\Theta$.
The idea is to group the summands into independent
subsequences and apply Bernstein's inequality to each subsequence.

Set $d_\gamma=D(\gamma,\theta)$.
Since each regressor $\varphi_k$ depends on $p$
consecutive independent inputs, the regressors
within each set
$I_r=\{k:0\leq k<n,\ k\equiv r\pmod p\}$,
$r=0,\ldots,p-1$, are independent.
{\bf For} $N_n(\gamma)$, we have
$\mathbb E\mathbf1_{\{g_k(\gamma)\neq g_k(\theta)\}}
=d_\gamma$,
$\left|\mathbf1_{\{g_k(\gamma)\neq g_k(\theta)\}}
-d_\gamma\right|\leq1$,
and
$\operatorname{Var}
(\mathbf1_{\{g_k(\gamma)\neq g_k(\theta)\}})
=d_\gamma(1-d_\gamma)\leq d_\gamma$.
Thus, applying Bernstein's inequality
\cite[Theorem~2.9.5]{Vershynin2026}
with $t=\sqrt{2|I_r|d_\gamma x}+2x/3$
gives
\[
\begin{aligned}
\mathbb P\left\{
\left|\sum_{k\in I_r}
\left[
\mathbf1_{\{g_k(\gamma)\neq g_k(\theta)\}}
-d_\gamma
\right]\right|
>t
\right\}\leq
2\exp\left(
-\frac{t^2}{2(|I_r|d_\gamma+t/3)}
\right)
\leq 2e^{-x},
\end{aligned}
\]
where the last inequality follows from
$t^2-2x(|I_r|d_\gamma+t/3)
=\frac{2x}{3}\sqrt{2|I_r|d_\gamma x}
\geq0$.

{\bf For} $H_n(\gamma)$, the centered summands
are bounded by $B$ and have total variance
at most $B^2|I_r|d_\gamma$.
Taking $t=B(\sqrt{2|I_r|d_\gamma x}+2x/3)$
gives the same probability bound.
Since $\sum_{r=0}^{p-1}\sqrt{|I_r|}
\leq\sqrt{pn}$, the triangle inequality
and the union bound yield, $\forall x>0$,
\begin{equation}
\label{eq:fixed-net-input-bounds}
\begin{aligned}
\mathbb P\left\{
\max\left\{
|N_n(\gamma)-nd_\gamma|,
|H_n(\gamma)-nQ(\gamma)|
\right\}
\right.\left.
>K(\sqrt{nd_\gamma x}+x)
\right\}
\leq Ke^{-x}.
\end{aligned}
\end{equation}

Furthermore, since
$\sqrt{nd_\gamma x}\leq(nd_\gamma+x)/2$,
we obtain
\begin{equation}
\label{eq:fixed-net-count-bound}
\mathbb P\left\{
N_n(\gamma)>K(nd_\gamma+x)
\right\}
\leq Ke^{-x}.
\end{equation}

\noindent\textit{Step 2.}
We next bound the martingale term $M_n(\gamma)$.
The idea is to use the bound on $N_n(\gamma)$ from Step~1
to control the predictable quadratic variation of
$M_n(\gamma)$ and then apply Freedman's inequality.

For fixed $\gamma\in\Theta$, we have
$|M_{k+1}(\gamma)-M_k(\gamma)|
=2|s_{k+1}-\eta_k|
|g_k(\theta)-g_k(\gamma)|\leq2$.
Applying Freedman's inequality
\cite[Theorem~1.1]{Tropp2011}
to both $M_n(\gamma)$ and $-M_n(\gamma)$
and using the union bound, with
$t=\sqrt{2vx}+4x/3$, and noting that
$t^2-2x(v+2t/3)
=\frac43x\sqrt{2vx}\geq0$,
we obtain
\begin{equation}
\label{eq:fixed-freedman-bound}
\begin{aligned}\mathbb P\left\{
|M_n(\gamma)|>\sqrt{2vx}+\frac43x,\,
V_n(\gamma)\leq v
\right\}\leq2e^{-x},
\ v,x>0.
\end{aligned}
\end{equation}

By \eqref{eq:fixed-martingale-variation},
$V_n(\gamma)\leq N_n(\gamma)$.
For any $x>0$, choose the deterministic
$v=K_0(nd_\gamma+x)$, where $K_0>0$
is sufficiently large.
Then \eqref{eq:fixed-net-count-bound} gives
$\mathbb P\{V_n(\gamma)>v\}\leq Ke^{-x}$.
Combining this with
\eqref{eq:fixed-freedman-bound}, we obtain
\[
\begin{aligned}
\mathbb P\left\{
|M_n(\gamma)|>\sqrt{2vx}+\frac43x
\right\}\leq
\mathbb P\{V_n(\gamma)>v\}+2e^{-x}\leq Ke^{-x}.
\end{aligned}
\]
Since $\sqrt{2vx}+4x/3
\leq K(\sqrt{nd_\gamma x}+x)$,
we conclude that
\begin{equation}
\label{eq:fixed-net-martingale-bound}
\mathbb P\left\{
|M_n(\gamma)|
>K(\sqrt{nd_\gamma x}+x)
\right\}
\leq Ke^{-x}.
\end{equation}

\noindent\textit{Step 3.}
We now establish the bounds in \eqref{eq:fixed-net-input-bounds}
and \eqref{eq:fixed-net-martingale-bound} simultaneously
on a finite net of $\Theta$.
The idea is to combine the probability bounds over
the net using the union bound and then apply the
Borel--Cantelli lemma.

Let $\varepsilon_n=(n+1)^{-1}$.
Since $\Theta$ is compact, there exists
a deterministic $\varepsilon_n$-net
$\mathcal N_n(\varepsilon_n)\subset\Theta$ such that
$|\mathcal N_n(\varepsilon_n)|\leq K(n+1)^{p}$
\cite[Proposition~4.2.10]{Vershynin2026}.

For each $\gamma\in\mathcal N_n(\varepsilon_n)$, define
$
T_n(\gamma):=
\sum_{k=0}^{n-1}
\mathbf1_{\{
|C-\varphi_k^\top\gamma|
\leq L\varepsilon_n\}}.
$
By \eqref{eq:fixed-slab-bound},
$\mathbb ET_n(\gamma)=O(n\varepsilon_n)$
for all sufficiently large $n$.
Applying Bernstein's inequality separately to the independent
summands within each class $I_r$, as in Step~1, we obtain
\begin{equation}
\label{eq:fixed-net-boundary-count}
\mathbb P\left\{
T_n(\gamma)>K(n\varepsilon_n+x)
\right\}
\leq Ke^{-x},
\qquad x>0.
\end{equation}
Now let $x_n=(p+2)\log(n+1)$,
$a_n(\gamma)=K(\sqrt{nd_\gamma x_n}+x_n)$,
and $b_n=K(n\varepsilon_n+x_n)$.
Define $E_n=\bigcup_{\gamma\in\mathcal N_n(\varepsilon_n)}
\big(\{|N_n(\gamma)-nd_\gamma|>a_n(\gamma)\}
\cup\{|H_n(\gamma)-nQ(\gamma)|>a_n(\gamma)\}
\cup\{|M_n(\gamma)|>a_n(\gamma)\}
\cup\{T_n(\gamma)>b_n\}\big)$.
By \eqref{eq:fixed-net-input-bounds},
\eqref{eq:fixed-net-martingale-bound},
and \eqref{eq:fixed-net-boundary-count},
the union bound gives
$
\mathbb P(E_n)
\leq K|\mathcal N_n(\varepsilon_n)|e^{-x_n}\leq K(n+1)^{-2}.
$
Since $\sum_{n=1}^{\infty}\mathbb P(E_n)<\infty$,
the Borel--Cantelli lemma
\cite[Theorem~2.3.1]{Durrett2019}
implies that
$\Omega_0=\bigcup_{m=1}^{\infty}
\bigcap_{n=m}^{\infty}E_n^c$
satisfies $\mathbb P(\Omega_0)=1$.
Thus, for every $\omega\in\Omega_0$,
there exists $n_0=n_0(\omega)$ such that
all four inequalities hold for every
$\gamma\in\mathcal N_n(\varepsilon_n)$ and $n\geq n_0$.

\noindent\textit{Step 4.}
We finally extend the bounds from
$\mathcal N_n(\varepsilon_n)$ to $\Theta$.
The idea is to approximate each $\beta\in\Theta$
by a nearby net point $\gamma$ and use the boundary
count $T_n(\gamma)$ from Step~3 to control the
resulting changes in the score.

Fix $\omega\in\Omega_0$.
For any $\beta\in\Theta$, choose
$\gamma\in\mathcal N_n(\varepsilon_n)$ such that
$\|\beta-\gamma\|\leq\varepsilon_n$.
If $g_k(\beta)\neq g_k(\gamma)$,
then $C$ lies between
$\varphi_k^\top\beta$ and
$\varphi_k^\top\gamma$. Hence,
$|C\!-\!\varphi_k^\top\gamma|
\!\leq\!|\varphi_k^\top(\beta\!-\!\gamma)|
\leq L\varepsilon_n$.
Thus, by the definition of $T_n(\gamma)$,
\begin{equation}
\label{eq:fixed-net-extension}
\begin{aligned}
|M_n(\beta)-M_n(\gamma)|\leq 2T_n(\gamma),\quad
|H_n(\beta)-H_n(\gamma)|\leq BT_n(\gamma).
\end{aligned}
\end{equation}

Moreover, by \eqref{eq:fixed-disagreement-bound}
and the triangle inequality, we have
\[
\begin{aligned}
|Q(\beta)-Q(\gamma)|
\leq BD(\beta,\gamma)
\leq K\varepsilon_n,\quad
d_\gamma
\leq D(\beta,\theta)+D(\beta,\gamma)\leq K(\|\beta-\theta\|+\varepsilon_n).
\end{aligned}
\]
Combining these estimates with the bounds
obtained in Step~3, we have
\[
\begin{aligned}
|M_n(\beta)|+|H_n(\beta)-nQ(\beta)|
&\leq
K\left(
\sqrt{nd_\gamma x_n}
+x_n+T_n(\gamma)+n\varepsilon_n
\right)\\
&\leq
K\left(
\sqrt{n(\|\beta-\theta\|+\varepsilon_n)x_n}
+x_n+n\varepsilon_n
\right).
\end{aligned}
\]
Since $n\varepsilon_n\leq1$ and
$x_n=(p+2)\log(n+1)$,
we obtain
\[
\begin{aligned}
|M_n(\beta)|+|H_n(\beta)-nQ(\beta)|\leq K\left(
\sqrt{n\|\beta-\theta\|\log(n+1)}
+\log(n+1)
\right).
\end{aligned}
\]
Since $\Omega_0$ in Step~3
does not depend on $\beta$, this bound
holds for all $\beta\in\Theta$, a.s.
\end{proof}

\subsection{Strong consistency and the rate of convergence}
\label{subsec:fixed-threshold-convergence}

We are now ready to bound the estimation error
$\|\widehat\theta_n^0-\theta\|$.
Combining the quadratic lower bound on $Q(\beta)$ in
\eqref{eq:fixed-quadratic-separation} with the uniform upper
bound on $|H_n(\beta)-nQ(\beta)|+|M_n(\beta)|$ in
\eqref{eq:fixed-uniform-score-bound}, and applying
\eqref{eq:fixed-score-comparison} at
$\beta=\widehat\theta_n^0$, we obtain the following result.

\begin{theorem}
\label{thm:fixed-threshold-maximum-score}
Suppose Assumptions~\ref{ass:parameter-set},
\ref{ass:information-structure},
\ref{ass:conditional-median}, and
\ref{ass:fixed-threshold-random-input} hold.
Then every measurable global maximizer
$\widehat\theta_n^0$ in \eqref{eq:original-estimator} satisfies
\begin{equation}
\label{eq:fixed-maximum-score-rate}
 \|\widehat\theta_n^0-\theta\|
 =O\!\left(\left\{\frac{\log(n+1)}{n}\right\}^{1/3}\right)
 \qquad\text{a.s.}
\end{equation}
\end{theorem}

\begin{proof}
Let $r_n=\|\widehat\theta_n^0-\theta\|$.
Since $\widehat\theta_n^0$ is a global maximizer,
$J_n(\widehat\theta_n^0)\geq J_n(\theta)$.
By \eqref{eq:fixed-score-decomposition}
and \eqref{eq:fixed-score-drift-lower},
there exists a constant $c>0$ such that
$
cH_n(\widehat\theta_n^0)
\leq -M_n(\widehat\theta_n^0).
$
Consequently,
\[
\begin{aligned}
cnQ(\widehat\theta_n^0)
\leq cH_n(\widehat\theta_n^0)
+c|H_n(\widehat\theta_n^0)
       -nQ(\widehat\theta_n^0)|\leq |M_n(\widehat\theta_n^0)|
+c|H_n(\widehat\theta_n^0)
       -nQ(\widehat\theta_n^0)|.
\end{aligned}
\]
By \eqref{eq:fixed-quadratic-separation},
$Q(\widehat\theta_n^0)\geq\kappa r_n^2$.
Moreover, 
Lemma~\ref{lem:fixed-uniform-score-bounds}
holds uniformly over $\Theta$, a.s.,
and hence also applies to
$\widehat\theta_n^0$.
Combining these estimates gives,
for all sufficiently large $n$,
\begin{equation}
\label{eq:fixed-rate-balance}
r_n^2
\leq K\left(
\sqrt{\frac{r_n\log(n+1)}{n}}
+\frac{\log(n+1)}{n}
\right),
\qquad\text{a.s.}
\end{equation}
It follows that either
$r_n^2\leq K\sqrt{r_n\log(n+1)/n}$
or $r_n^2\leq K\log(n+1)/n$.
If $r_n>0$, the first inequality yields
$r_n^3\leq K\log(n+1)/n$,
while the second yields
$r_n^2\leq K\log(n+1)/n$.
Since $\log(n+1)/n\to0$,
both imply
$r_n=O((\log(n+1)/n)^{1/3})$, a.s.
The same bound is immediate if $r_n=0$.
Thus, \eqref{eq:fixed-maximum-score-rate}
holds, and $\widehat\theta_n^0\to\theta$ a.s.
\end{proof}

\begin{remark}[Measurable maximizers]
\label{rem:fixed-measurable-maximizer}
We show that the estimator in
\eqref{eq:original-estimator} admits an
$\mathcal F_n$-measurable global maximizer.
Let $X_n=(\varphi_0,\ldots,\varphi_{n-1})$.
For each $a=(a_1,\ldots,a_n)\in\{0,1\}^n$
and $x=(x_0,\ldots,x_{n-1})$, define
$
A_a(x):=
\{\beta\in\Theta:
\mathbf1_{\{x_k^\top\beta\leq C\}}
=a_{k+1},\ 0\leq k<n
\}.
$
For each fixed $x$, the set $A_a(x)$ is the intersection
of $\Theta$, finitely many closed half-spaces, and finitely
many open half-spaces. Hence, it is a relatively open subset
of a compact set and is therefore $\sigma$-compact.
Moreover, the graph
$\{(x,\beta):\beta\in A_a(x)\}$
is Borel.
By \cite[Theorem~1]{BrownPurves1973},
$B_a=\{x:A_a(x)\neq\varnothing\}$
is Borel, and there exists a Borel
measurable selection
$\psi_a:B_a\to\Theta$ satisfying
$\psi_a(x)\in A_a(x)$ for all $x\in B_a$.
For each $a\in\{0,1\}^n$, define
$
S_n(a):=\frac1n\sum_{k=0}^{n-1}
\mathbf1_{\{s_{k+1}=a_{k+1}\}}.
$
Since $\Theta$ is nonempty, the set
$\{a\in\{0,1\}^n:X_n\in B_a\}$
is nonempty.
Let $a^*$ be a maximizer of $S_n(a)$
over this set, with ties broken by a fixed ordering.
Since $\{X_n\in B_a\}$ and $S_n(a)$
are $\mathcal F_n$-measurable for
every $a$, and there are only finitely
many prediction vectors, $a^*$ is
$\mathcal F_n$-measurable.
Consequently,
$\widehat\theta_n^0:=\psi_{a^*}(X_n)$
is $\mathcal F_n$-measurable and satisfies
$
J_n(\widehat\theta_n^0)
=S_n(a^*)
=\max_{\beta\in\Theta}J_n(\beta).
$
Thus, $\widehat\theta_n^0$ is an
$\mathcal F_n$-measurable global maximizer.
\end{remark}

\subsection{Computational complexity}
\label{subsec:maximum-score-complexity}

Theorem~\ref{thm:fixed-threshold-maximum-score}
establishes the statistical properties of the maximum-score
estimator $\widehat\theta_n^0$.
A further question is how difficult it is to compute this
estimator.
We next examine the worst-case computational complexity
of \eqref{eq:original-estimator} for deterministic FIR data
when the FIR order $p$ is allowed to vary.

\begin{theorem}
\label{thm:maximum-score-np-hard}
Finding a global minimizer of \eqref{eq:original-estimator}
is NP-hard when the FIR order $p$ is part of the problem input.
\end{theorem}

\begin{proof}
We prove the result by a reduction from the maximum independent
set problem \cite{Karp1972}.
It suffices to consider $C=1$, $\Theta=[0,1]^p$,
and inputs $u_k\in\{0,1,2\}$ with zero initial values.
Let $G=(V,E)$ be a simple undirected graph with
$V=\{1,\ldots,p\}$, and let $\alpha(G)$ denote the size
of its maximum independent set.

We first construct $m=p+2|E|$ regressor-observation pairs.
For each vertex $i\in V$, include $(2e_i,0)$, and for each
edge $\{i,j\}\in E$, include two copies of $(e_i+e_j,1)$,
where $e_i$ is the $i$th coordinate vector.
Denote these pairs by $(v_\ell,z_\ell)$, $\ell=1,\ldots,m$.
With $C=1$, the number of correct predictions is
\[
S_G(\beta)
=\sum_{i=1}^p\mathbf1_{\{\beta_i>1/2\}}
+2\sum_{\{i,j\}\in E}
\mathbf1_{\{\beta_i+\beta_j\leq1\}}.
\]

Suppose $\beta_i+\beta_j>1$ for some $\{i,j\}\in E$.
Setting $\beta_i=0$ increases the edge contribution by
at least two and decreases the vertex contribution by
at most one.
Thus, every maximizer satisfies $\beta_i+\beta_j\leq1$
for all edges.
Hence, $I(\beta)=\{i:\beta_i>1/2\}$ is an independent set,
and $S_G(\beta)\leq2|E|+\alpha(G)$.
Conversely, the indicator vector of a maximum independent
set attains this bound. Therefore,
$\max_{\beta\in[0,1]^p}S_G(\beta)=2|E|+\alpha(G)$.

To obtain the FIR regressors, let $t_\ell=4p(\ell-1)$.
For each $\ell=1,\ldots,m$, set the inputs from
$u_{t_\ell}$ to $u_{t_\ell+4p-1}$ to two consecutive copies
of $(v_{\ell,p},\ldots,v_{\ell,1},0,\ldots,0)$,
where each copy ends with $p$ zeros.
This gives $n=4pm$ scalar inputs and $n$ FIR regressors.
By construction,
$\varphi_{t_\ell+r}=\varphi_{t_\ell+2p+r}$
for $r=0,\ldots,2p-1$, and
$\varphi_{t_\ell+p-1}=v_\ell$.
Set $(s_{t_\ell+r+1},s_{t_\ell+2p+r+1})=(z_\ell,z_\ell)$
if $r=p-1$, and $(0,1)$ otherwise.

For $r\ne p-1$, the identical regressors and opposite
observations give exactly one correct prediction.
For $r=p-1$, both observations equal $z_\ell$.
Hence,
\[
nJ_n(\beta)
=\sum_{\ell=1}^m
\left(2p-1+2\mathbf1_{\{g(\beta,v_\ell)=z_\ell\}}\right)
=m(2p-1)+2S_G(\beta).
\]
Thus, any global minimizer of $F_n^0$ yields a maximum
independent set $I(\beta)$ of $G$.
Since the construction uses
$n=4p(p+2|E|)=O(p^3)$ observations,
it can be completed in polynomial time.
This completes the proof.
\end{proof}

The NP-hardness result motivates the search for alternative
estimation methods that do not require finding a global
minimizer of \eqref{eq:original-estimator}.

\section{Smoothing and recursive estimation}
\label{sec:smoothing-recursive-estimation}

The preceding section establishes the convergence properties
of the maximum-score estimator and reveals the computational
difficulty of finding a global minimizer.
For real-time prediction and control, it is desirable to update
the parameter estimate as each new observation arrives rather
than repeatedly solve \eqref{eq:original-estimator}.
To address this issue, we introduce a smooth approximation
of the objective function, develop a recursive identification
algorithm, and establish its convergence properties.

\subsection{Construction of the recursive algorithm}
\label{subsec:chks-objective}
\label{subsec:chks-recursive-update}

The objective function $F_n^0$ is locally constant away from
the prediction boundaries $\varphi_k^\top\beta=C$
and thus provides no useful gradient information.
To develop a gradient-based estimation method,
we introduce a smooth approximation of the binary prediction
$g_k(\beta)$.

{\bf Smoothing of the objective function.}
Noting that $\mathbf{1}_{\{z\geq0\}}$ is the derivative of
$[z]_+=\max\{z,0\}$ for $z\neq0$, we consider the CHKS
approximation $P_\mu(z)=(z+\sqrt{z^2+4\mu^2})/2$
with $\mu>0$ \cite{QiSunZhou2000}. Its derivative,
\begin{equation}
\label{eq:chks-step}
H_\mu(z)=P_\mu'(z)
=\frac12\left(1+\frac{z}{\sqrt{z^2+4\mu^2}}\right),
\end{equation}
satisfies $H_\mu(0)=1/2$ and
$H_\mu(z)\to\mathbf1_{\{z\geq0\}}$ for $z\neq0$ as
$\mu\downarrow0$. Replacing
$g_k(\beta)=\mathbf1_{\{C-\varphi_k^\top\beta\geq0\}}$
by $H_\mu(C-\varphi_k^\top\beta)$ yields the smoothed
objective function
\begin{equation}
\label{eq:chks-objective}
F_n^\mu(\beta)
=-\frac1n\sum_{k=0}^{n-1}
\left[1-s_{k+1}+(2s_{k+1}-1)
H_\mu(C-\varphi_k^\top\beta)\right],
\qquad \beta\in\Theta.
\end{equation}
Let $K_\mu(z)=H_\mu'(z)=2\mu^2/(z^2+4\mu^2)^{3/2}$.
The gradient of the smoothed loss associated with the
$n$th observation is
\begin{equation}
\label{eq:chks-kernel-gradient}
G_{n,\mu}(\beta)
=(2s_n-1)K_\mu(C-\varphi_{n-1}^\top\beta)
\varphi_{n-1},
\end{equation}
and hence
$\nabla F_n^\mu(\beta)=n^{-1}\sum_{j=1}^nG_{j,\mu}(\beta)$.
The weight $K_\mu(C-\varphi_{n-1}^\top\beta)$
is larger when the predicted output
$\varphi_{n-1}^\top\beta$ is closer to the threshold $C$.

{\bf Construction of the recursive update.}
We use the gradient contribution from each new observation
to update the estimate at every sampling time.

Assume that $\Theta$ is convex, and let $\mu_n>0$ and
$\gamma_n>0$ be the smoothing parameter and step size
at time $n$, respectively.
Following the proximal gradient method, we linearize
the latest smoothed loss at $\theta_{n-1}$ and add
a quadratic term to control the size of the update.
This gives
\begin{equation}
\label{eq:chks-proximal-update}
\theta_n
=\operatorname*{arg\,min}_{\beta\in\Theta}
\left\{
G_{n,\mu_n}(\theta_{n-1})^\top(\beta-\theta_{n-1})
+\frac{\|\beta-\theta_{n-1}\|^2}{2\gamma_n}
\right\}.
\end{equation}
Completing the square gives
$\theta_n=\Pi_\Theta(\theta_{n-1}
-\gamma_nG_{n,\mu_n}(\theta_{n-1}))$,
where $\Pi_\Theta$ denotes the Euclidean projection onto
$\Theta$.
The resulting recursive method, which requires no knowledge
of the noise distribution, is given in
Algorithm~\ref{alg:recursive-projected-gradient}.

\begin{algorithm}[t]
\caption{Recursive projected maximum-score estimation}
\label{alg:recursive-projected-gradient}
\begin{algorithmic}[1]
\Require Convex parameter set $\Theta$, deterministic initial
estimate $\theta_0\in\Theta$, fixed threshold $C$,
smoothing parameters $\{\mu_n\}$, and step sizes $\{\gamma_n\}$.
\For{$n=1,2,\ldots$}
    \State Observe $(s_n,\varphi_{n-1})$ and set
    $z_n=C-\varphi_{n-1}^\top\theta_{n-1}$.
    \State Compute $G_n=(2s_n-1)
    \frac{2\mu_n^2}{(z_n^2+4\mu_n^2)^{3/2}}\varphi_{n-1}$.
    \State Update
    $\theta_n=\Pi_\Theta(\theta_{n-1}-\gamma_nG_n)$.
\EndFor
\end{algorithmic}
\end{algorithm}

We next study how the choices of $\mu_n$ and $\gamma_n$
affect the convergence of $\theta_n$ to $\theta$.

\subsection{Convergence of the recursive estimates}
\label{subsec:chks-convergence}

We start with the squared estimation error
$V_n=\|\theta_n-\theta\|^2$.
Let $G_n=G_{n,\mu_n}(\theta_{n-1})$.
By the nonexpansiveness of projection and $\theta\in\Theta$,
the update in Algorithm~\ref{alg:recursive-projected-gradient}
gives
\begin{equation}
\label{eq:chks-one-step-error}
V_n\leq V_{n-1}
 -2\gamma_n(\theta_{n-1}-\theta)^\top G_n
 +\gamma_n^2\|G_n\|^2.
\end{equation}
To control the estimation error through
\eqref{eq:chks-one-step-error}, we seek a lower bound
on $(\theta_{n-1}-\theta)^\top G_n$ and an upper bound
on $\|G_n\|^2$.
Since the weight $K_\mu(C-x^\top\beta)$ is largest when
$x^\top\beta=C$, we strengthen the threshold condition in
Assumption~\ref{ass:fixed-threshold-random-input} to ensure that
$x^\top\beta=C$ has a solution in $(-U,U)^p$ for every
$\beta\in\Theta$.
We also impose a Lipschitz condition on
$F_n(\cdot\mid\mathcal F_{n-1})$ to control the difference
between its values at $C-x^\top\theta$ and
$x^\top(\beta-\theta)$.
Set $L=\sqrt p\,U$, $R_\Theta=\sup_{\beta\in\Theta}\|\beta\|$,
and $B_*=|C|+2LR_\Theta$.

\begin{assumption}
\label{ass:chks-recursive}
The set $\Theta$ is convex and
$0<|C|<U\inf_{\beta\in\Theta}\|\beta\|_1$.
There is a constant $L_F>0$ such that, almost surely,
\begin{equation}
\label{eq:chks-cdf-lipschitz}
|F_n(t\mid\mathcal F_{n-1})-F_n(t'\mid\mathcal F_{n-1})|
\leq L_F|t-t'|
\end{equation}
simultaneously for every $n\geq1$ and $t,t'\in[-B_*,B_*]$.
\end{assumption}

\begin{remark}
A sufficient condition for \eqref{eq:chks-cdf-lipschitz}
is that the conditional densities of $w_n$ given
$\mathcal F_{n-1}$ are uniformly bounded above.
This allows us to accommodate a wide range of time-varying
noise distributions, including Gaussian, Laplace, and
Cauchy distributions whose scale parameters are bounded
away from zero \cite{Ahlgren2026,Blasques2024}.
\end{remark}

{\bf Bounds on $(\theta_{n-1}-\theta)^\top G_n$
and $\|G_n\|^2$.}
Since these two terms in \eqref{eq:chks-one-step-error}
depend on random observations, we control them through
conditional expectations.
For $p>1$, $\theta_{n-1}$ and $\varphi_{n-1}$ may depend on
common inputs. To handle this dependence, define
the filtration
$\mathcal G_n=\sigma(u_{-p+1},\ldots,u_{n-1},s_1,\ldots,s_n)$
for $n\geq0$.
Then $\theta_n$ is $\mathcal G_n$-measurable and
$\mathcal G_n\subseteq\mathcal F_n$ by
Assumption~\ref{ass:information-structure}. Moreover,
by (A1) of Assumption~\ref{ass:fixed-threshold-random-input},
$\varphi_{n-1}$ is independent of
$\sigma(\mathcal G_{n-p},w_n)$ for $n\geq p$.
We therefore first establish a lower bound on
$(\beta-\theta)^\top
\mathbb E[G_{n,\mu}(\beta)\mid\mathcal G_{n-p}]$
for a $\mathcal G_{n-p}$-measurable $\beta\in\Theta$.
Since
$\|G_{n,\mu}(\beta)\|\leq
L K_\mu(C-\varphi_{n-1}^\top\beta)$,
it suffices to bound the moments of
$K_\mu(C-\varphi_{n-1}^\top\beta)$
to control those of $G_{n,\mu}(\beta)$.
The following lemma establishes these bounds.

\begin{lemma}
\label{lem:chks-gradient-bounds}
Under Assumptions~\ref{ass:parameter-set}--\ref{ass:chks-recursive},
there exist constants $\lambda,A,\bar\mu>0$ such that, for
$n\geq p$, $0<\mu\leq\bar\mu$, and any
$\mathcal G_{n-p}$-measurable $\beta\in\Theta$,
\begin{equation}
\label{eq:chks-gradient-drift}
(\beta-\theta)^\top
\mathbb E[G_{n,\mu}(\beta)\mid\mathcal G_{n-p}]
\geq\lambda\|\beta-\theta\|^2-A\mu\|\beta-\theta\|
\quad {\rm a.s.}
\end{equation}
Moreover, with $r=C-\varphi_{n-1}^\top\beta$,
\begin{equation}
\label{eq:chks-kernel-moments}
\mathbb E[K_\mu(r)\mid\mathcal G_{n-p}]\leq A,
\qquad
\mathbb E[K_\mu(r)^2\mid\mathcal G_{n-p}]\leq A/\mu
\quad {\rm a.s.}
\end{equation}
\end{lemma}

\begin{remark}
Applying \eqref{eq:chks-gradient-drift} at $\beta=\theta_{n-p}$
gives a negative term
$-2\lambda\gamma_n\|\theta_{n-p}-\theta\|^2$
in the error analysis.
The moment bounds in \eqref{eq:chks-kernel-moments}
help control the gradient difference between $\theta_{n-p}$
and $\theta_{n-1}$ and the second moment of $G_n$.
Together, these bounds allow us to derive a recursive
upper bound on $V_n$ from \eqref{eq:chks-one-step-error}.
\end{remark}

\begin{proof}
We divide the proof into three steps.

\noindent\textit{Step 1.}
We first prove \eqref{eq:chks-kernel-moments}.
The idea is to bound the density of the threshold argument
uniformly in $\beta$ and integrate the kernel against this density.

Let $\Phi$ have the common regressor density
$f_\Phi(x)\!=\!\prod_{i=1}^p f_u(x_i)$ on $[-U,U]^p$.
Let $b_*=\inf_{\beta\in\Theta}\|\beta\|_1>0$.
Since $\|\beta\|_1\ge b_*$ for every $\beta\in\Theta$,
there exists an index $j$ such that
$|\beta_j|\ge b_*/p$.
Conditioning on $\Phi_{-j}:=(\Phi_i)_{i\ne j}$,
the conditional density of
$r=C-\Phi^\top\beta$ is bounded by
$\overline f/|\beta_j|\leq D_*:=p\overline f/b_*$. Taking expectation over $\Phi_{-j}$,                                 the density of $r$ is also bounded
by $D_*$, uniformly in $\beta$.
Direct integration gives
\begin{equation}
\label{eq:chks-integrals}
\int_{\mathbb R}K_\mu(t)\,dt=1,
\qquad
\int_{\mathbb R}|t|K_\mu(t)\,dt=2\mu,
\qquad
\int_{\mathbb R}K_\mu(t)^2\,dt=\frac{3\pi}{64\mu}.
\end{equation}
Since $\beta$ is $\mathcal G_{n-p}$-measurable
and $\varphi_{n-1}$ is independent of
$\mathcal G_{n-p}$, the conditional density
of $r=C-\varphi_{n-1}^\top\beta$
given $\mathcal G_{n-p}$ is bounded by $D_*$. By \eqref{eq:chks-integrals}, we have
\[
\begin{aligned}
\mathbb E[K_\mu(r)\mid\mathcal G_{n-p}]
\le D_*,\quad
\mathbb E[K_\mu(r)^2\mid\mathcal G_{n-p}]\le \frac{3\pi D_*}{64\mu},\quad
\mathbb E[|r|K_\mu(r)\mid\mathcal G_{n-p}]\le 2D_*\mu.
\end{aligned}
\]

\noindent\textit{Step 2.}
We next establish the uniform matrix bound \eqref{eq:chks-matrix-bound}.
The idea is to integrate over a cylinder around the boundary
$x^\top\beta=C$.

As in the proof of Lemma~\ref{lem:fixed-design-geometry},
we use a similar geometric argument to show that
there exist constants $\kappa_*,\bar\mu>0$ such that
\begin{equation}
\label{eq:chks-matrix-bound}
M_\mu(\beta):=
\mathbb E[K_\mu(C-\Phi^\top\beta)\Phi\Phi^\top]
\succeq\kappa_* I
\end{equation}
for all $\beta\in\Theta$ and $0<\mu\leq\bar\mu$.
Set $\delta=U-|C|/b_*>0$ and choose $0<\rho<\delta/3$.
For each $\beta$, define
$x_\beta=C\operatorname{sign}(\beta)/\|\beta\|_1$ and
$v_\beta=\beta/\|\beta\|$, with $\operatorname{sign}(0)=0$.
Then $\beta^\top x_\beta=C$ and
$\|x_\beta\|_\infty\leq U-\delta$.
The disk
$\mathcal D_\beta=\{x_\beta+y:y^\top\beta=0,\ \|y\|\leq\rho\}$
and the cylinder
$\{x+t v_\beta:x\in\mathcal D_\beta,\ |t|\leq\rho\}$
lie in $(-U,U)^p$.
Choose $\bar\mu\leq\rho\inf_{\beta\in\Theta}\|\beta\|$.
Integrating over $x\in\mathcal D_\beta$ and
$|t|\leq\mu/\|\beta\|$, and using $f_\Phi\geq\underline f^{\,p}$,
gives
\begin{equation}
\label{eq:chks-cylinder-bound}
M_\mu(\beta)
\succeq\frac{\underline f^{\,p}}{\sqrt5\|\beta\|}
\int_{\mathcal D_\beta}xx^\top\,d\sigma(x).
\end{equation}
Indeed, $C-\beta^\top(x+t v_\beta)=-t\|\beta\|$.
The cross terms vanish because $K_\mu$ is even, the term in
$t^2v_\beta v_\beta^\top$ is positive semidefinite, and
$\int_{-\mu}^{\mu}K_\mu(t)\,dt=1/\sqrt5$.
Here $\sigma$ is the $(p-1)$-dimensional measure on the disk.

For $p\geq2$, write $x=x_\beta+y$,
where $y^\top v_\beta=0$ and $\|y\|\le\rho$.
By symmetry,
\begin{equation}
\label{eq:chks-disk-moment}
\begin{aligned}
\int_{\mathcal D_\beta}xx^\top\,d\sigma(x)
&=\nu_\rho x_\beta x_\beta^\top
+\int_{\substack{y^\top v_\beta=0,\
                 \|y\|\le\rho}}
yy^\top\,d\sigma(y)\\
&=\nu_\rho\left[
x_\beta x_\beta^\top
+\frac{\rho^2}{p+1}
(I-v_\beta v_\beta^\top)\right],
\end{aligned}
\end{equation}
where $\nu_\rho$ is the volume of the
$(p-1)$-dimensional ball of radius $\rho$.
We have $\|x_\beta\|\le L$ and
$|v_\beta^\top x_\beta|
=|C|/\|\beta\|\ge |C|/R_\Theta$.
For any $z\in\mathbb R^p$,
\[
\begin{aligned}
z^\top\left[
x_\beta x_\beta^\top+
\frac{\rho^2}{p+1}(I-v_\beta v_\beta^\top)
\right]z=(x_\beta^\top z)^2+
\frac{\rho^2}{p+1}
\left(\|z\|^2-(v_\beta^\top z)^2\right).
\end{aligned}
\]
The right-hand side is zero only if
$z$ is parallel to $v_\beta$ and
$x_\beta^\top z=0$.
Since $v_\beta^\top x_\beta=C/\|\beta\|\ne0$,
this implies $z=0$.
Since the smallest eigenvalue is continuous
in $(x,v)$ and the set
$\{(x,v):\|x\|\le L,\ \|v\|=1,
\ |v^\top x|\ge |C|/R_\Theta\}$
is compact, there exists
$c_*>0$, independent of $\beta$, such that
$x_\beta x_\beta^\top+
\frac{\rho^2}{p+1}(I-v_\beta v_\beta^\top)
\succeq c_*I.$

For $p=1$, $\mathcal D_\beta=\{C/\beta\}$,
so $\int_{\mathcal D_\beta}x^2\,d\sigma(x)
=(C/\beta)^2\ge C^2/R_\Theta^2$.
Combining this bound with
\eqref{eq:chks-cylinder-bound} and
\eqref{eq:chks-disk-moment}
proves \eqref{eq:chks-matrix-bound}.

\noindent\textit{Step 3.}
Finally, we prove the lower bound \eqref{eq:chks-gradient-drift}
by combining \eqref{eq:chks-matrix-bound} with
Assumptions~\ref{ass:conditional-median},
\ref{ass:fixed-threshold-random-input}, and
\ref{ass:chks-recursive}.
Let $\overline F_n(t)=\mathbb P(w_n\leq t\mid\mathcal G_{n-p})$.
Since $\mathcal G_{n-p}\subseteq\mathcal F_{n-1}$,
the tower property gives
$\overline F_n(t)=
\mathbb E[F_n(t\mid\mathcal F_{n-1})
\mid\mathcal G_{n-p}]$.
By Assumption~\ref{ass:conditional-median}
and \eqref{eq:chks-cdf-lipschitz},
we have $\overline F_n(0)=1/2$, and
$\overline F_n$ satisfies the same Lipschitz bound.

As in the derivation of \eqref{eq:fixed-uniform-noise-growth},
with $B$ replaced by $B_*$, and taking conditional expectations
given $\mathcal G_{n-p}$, we obtain
$t[2\overline F_n(t)-1]\geq K_F^*t^2$,
where $K_F^*=c_F\min\{1,t_0/B_*\}>0$.
By continuity, this inequality holds simultaneously for all
$t\in[-B_*,B_*]$ a.s.
Since $\varphi_{n-1}$ is independent of
$\sigma(\mathcal G_{n-p},w_n)$, we have
$
\mathbb E[2s_n-1\mid\mathcal G_{n-p},\varphi_{n-1}]
=2\overline F_n(C-\varphi_{n-1}^\top\theta)-1.
$
It follows from \eqref{eq:chks-kernel-gradient} that
\begin{equation}
\label{eq:chks-conditional-gradient}
\begin{aligned}
\mathbb E[G_{n,\mu}(\beta)\mid\mathcal G_{n-p}]
=\int_{[-U,U]^p}
[2\overline F_n(C-x^\top\theta)-1]{}
K_\mu(C-x^\top\beta)x f_\Phi(x)\,dx.
\end{aligned}
\end{equation}
Since $C-x^\top\theta$ and $x^\top(\beta-\theta)$ belong to
$[-B_*,B_*]$, the preceding bounds on $\overline F_n$ give,
for every $x\in[-U,U]^p$,
\begin{align}
x^\top(\beta-\theta)
[2\overline F_n(C-x^\top\theta)-1]&=x^\top(\beta-\theta)
[2\overline F_n(x^\top(\beta-\theta))-1]\nonumber\\
&\quad +2x^\top(\beta-\theta)
[\overline F_n(C-x^\top\theta)
-\overline F_n(x^\top(\beta-\theta))]\nonumber\\
&\ge K_F^*|x^\top(\beta-\theta)|^2
-2L_F|x^\top(\beta-\theta)|
|C-x^\top\beta|.\label{eq:chks-pointwise-bound}
\end{align}
Multiplying \eqref{eq:chks-pointwise-bound} by
$K_\mu(C-x^\top\beta)f_\Phi(x)\geq0$
and integrating over $[-U,U]^p$ gives
\[
\scalebox{0.93}{$\displaystyle
\begin{aligned}
&(\beta-\theta)^\top
\mathbb E[G_{n,\mu}(\beta)\mid\mathcal G_{n-p}]
\overset{\eqref{eq:chks-pointwise-bound}}{\geq}
K_F^*\int_{[-U,U]^p}
|x^\top(\beta-\theta)|^2
K_\mu(C-x^\top\beta)f_\Phi(x)\,dx\\
&\quad-2L_F\int_{[-U,U]^p}
|x^\top(\beta-\theta)||C-x^\top\beta|
K_\mu(C-x^\top\beta)f_\Phi(x)\,dx\\
&\overset{\|x\|\le L}{\geq}
K_F^*(\beta-\theta)^\top
M_\mu(\beta)(\beta-\theta)
-2L_FL\|\beta-\theta\|
\int_{[-U,U]^p}|C-x^\top\beta|
K_\mu(C-x^\top\beta)f_\Phi(x)\,dx\\
&\overset{\substack{
\eqref{eq:chks-matrix-bound},\
\eqref{eq:chks-integrals}}}{\geq}
K_F^*\kappa_*\|\beta-\theta\|^2
-4L_FLD_*\mu\|\beta-\theta\|.
\end{aligned}
$}
\]
Thus, \eqref{eq:chks-gradient-drift} holds with
$\lambda=K_F^*\kappa_*$ and
$A=D_*\max\{2,4L_FL\}$.
\end{proof}

{\bf Convergence rates of the recursive estimates.}
We now combine the bounds in Lemma~\ref{lem:chks-gradient-bounds}
with \eqref{eq:chks-one-step-error} to establish the convergence
rates of $\theta_n$.

\begin{theorem}
\label{thm:chks-recursive-rates}
Under Assumptions~\ref{ass:parameter-set}--\ref{ass:chks-recursive}
with fixed $p$, let $\{\theta_n\}$ be generated by
Algorithm~\ref{alg:recursive-projected-gradient}
with a deterministic initial estimate $\theta_0\in\Theta$.
Set
\begin{equation}
\label{eq:chks-parameter-choice}
\mu_n=\mu_0n^{-1/3},
\qquad \gamma_n=\frac an,
\qquad \mu_0>0,\quad a\lambda>\frac13,
\end{equation}
where $\lambda$ is given in Lemma~\ref{lem:chks-gradient-bounds}.
Then
\begin{equation}
\label{eq:chks-mean-square-rate}
\mathbb E\|\theta_n-\theta\|^2=O(n^{-2/3}),
\end{equation}
and for every $\varepsilon>0$,
\begin{equation}
\label{eq:chks-almost-sure-rate}
\|\theta_n-\theta\|^2
=o\!\left(n^{-2/3}(\log n)^{1+\varepsilon}\right)
\qquad{\rm a.s.}
\end{equation}
\end{theorem}

\begin{proof}
Set $\widetilde\theta_n=\theta_n-\theta$ and
$V_n=\widetilde\theta_n^\top\widetilde\theta_n$.
We divide the proof into four steps.
Below, $K$ denotes a positive constant independent of $n$,
whose value may change between bounds.
All estimates start at a sufficiently large deterministic index
so that $n\geq p$ and $\mu_n\leq\bar\mu$,
where $\bar\mu$ is given in
Lemma~\ref{lem:chks-gradient-bounds}.

\noindent\textit{Step 1.}
We first bound the difference between the gradients evaluated
at $\theta_{n-1}$ and $\theta_{n-p}$.
The idea is to bound $\|\theta_{n-1}-\theta_{n-p}\|$
and use this bound to estimate the gradient difference.
Since $K_\mu(z)\leq1/(4\mu)$,
$\|\varphi_{j-1}\|\leq L$, and projection
is nonexpansive,
$\|\theta_j-\theta_{j-1}\|
\leq\gamma_j\|G_j\|
\leq L\gamma_j/(4\mu_j)$.
By the triangle inequality,
\begin{equation}
\label{eq:chks-delay-distance}
\begin{aligned}
\|\theta_{n-1}-\theta_{n-p}\|
\leq\delta_n:=
\sum_{j=n-p+1}^{n-1}
\frac{L\gamma_j}{4\mu_j}=O(n^{-2/3}),
\end{aligned}
\end{equation}
where the last bound follows from
$\gamma_j=a/j$, $\mu_j=\mu_0j^{-1/3}$,
and fixed $p$.

The sum is zero when $p=1$.
By the definition of $K_\mu$,
$|K_\mu'(z)|/K_\mu(z)
=3|z|/(z^2+4\mu^2)\leq3/(4\mu)$.
Thus, $|\log(K_\mu(z+h)/K_\mu(z))|\leq 3|h|/(4\mu)$.
For $|h|\leq\mu$, this gives
\begin{equation}
\label{eq:chks-kernel-shift}
K_\mu(z+h)\leq KK_\mu(z),
\qquad
|K_\mu(z+h)-K_\mu(z)|
\leq\frac{K|h|}{\mu}K_\mu(z).
\end{equation}

Write $G_n=G_{n,\mu_n}(\theta_{n-1})$,
$\overline G_n=G_{n,\mu_n}(\theta_{n-p})$, and
$\Delta_n=G_n-\overline G_n$.
Let $z_n=C-\varphi_{n-1}^\top\theta_{n-1}$ and
$\bar z_n=C-\varphi_{n-1}^\top\theta_{n-p}$.
By \eqref{eq:chks-delay-distance},
$|z_n-\bar z_n|\leq L\delta_n\leq\mu_n$
for all sufficiently large $n$.
It follows from \eqref{eq:chks-kernel-shift} that
\[
\begin{aligned}
\|\Delta_n\|
&\leq L|K_{\mu_n}(z_n)-K_{\mu_n}(\bar z_n)|
\leq\frac{K\delta_n}{\mu_n}K_{\mu_n}(\bar z_n),\\
\|G_n\|&\leq LK_{\mu_n}(z_n)
\leq KK_{\mu_n}(\bar z_n).
\end{aligned}
\]
Since $\theta_{n-p}$ is $\mathcal G_{n-p}$-measurable,
taking conditional expectations of the preceding
inequalities given $\mathcal G_{n-p}$ and applying
\eqref{eq:chks-kernel-moments} give
\begin{equation}
\label{eq:chks-adapted-moments}
\begin{aligned}
\mathbb E[\|\Delta_n\|\mid\mathcal G_{n-p}]
\leq K\delta_n/\mu_n,\
\mathbb E[\|G_n\|\mid\mathcal G_{n-p}]
\leq K,\
\mathbb E[\|G_n\|^2\mid\mathcal G_{n-p}]
\leq K/\mu_n.
\end{aligned}
\end{equation}

\noindent\textit{Step 2.}
We derive a recursive inequality for $V_n$.
The idea is to decompose the inner product
$(\theta_{n-1}-\theta)^\top G_n$ in
\eqref{eq:chks-one-step-error} and apply the bounds
in Lemma~\ref{lem:chks-gradient-bounds} and Step~1.

Let $\xi_n=-2\gamma_n\widetilde\theta_{n-p}^\top
(\overline G_n-\mathbb E[\overline G_n\mid\mathcal G_{n-p}])$.
Then $\mathbb E[\xi_n\mid\mathcal G_{n-p}]=0$.
By the nonexpansiveness of projection, we have
$
V_n
\leq\|\widetilde\theta_{n-1}-\gamma_nG_n\|^2
=V_{n-1}-2\gamma_n\widetilde\theta_{n-1}^\top G_n
+\gamma_n^2\|G_n\|^2.
$
By \eqref{eq:chks-delay-distance}, we have
\[
\begin{aligned}
-2\gamma_n&\widetilde\theta_{n-1}^\top G_n
={}-2\gamma_n\widetilde\theta_{n-p}^\top\overline G_n
-2\gamma_n\widetilde\theta_{n-p}^\top\Delta_n
-2\gamma_n(\widetilde\theta_{n-1}
-\widetilde\theta_{n-p})^\top G_n\\
\leq{}&-2\gamma_n\widetilde\theta_{n-p}^\top
\mathbb E[\overline G_n\mid\mathcal G_{n-p}]
+\xi_n+2\gamma_n\|\widetilde\theta_{n-p}\|\|\Delta_n\|
+2\gamma_n\delta_n\|G_n\|\\
\overset{\eqref{eq:chks-gradient-drift}}{\leq}{}&
-2\lambda\gamma_n\|\widetilde\theta_{n-p}\|^2
+\xi_n+2A\gamma_n\mu_n\|\widetilde\theta_{n-p}\|+2\gamma_n\|\widetilde\theta_{n-p}\|\|\Delta_n\|+2\gamma_n\delta_n\|G_n\|.
\end{aligned}
\]
Since $V_{n-1}\leq\|\widetilde\theta_{n-p}\|^2
+2\delta_n\|\widetilde\theta_{n-p}\|+\delta_n^2$,
we obtain
\begin{equation}
\label{eq:chks-lyapunov-recursion}
V_n\leq(1-2\lambda\gamma_n)V_{n-1}+\xi_n+R_n,
\end{equation}
where
\begin{align}
R_n={}&2\gamma_n(A\mu_n+2\lambda\delta_n)
\|\widetilde\theta_{n-p}\|
+2\lambda\gamma_n\delta_n^2\nonumber\\
&+2\gamma_n\|\widetilde\theta_{n-p}\|\|\Delta_n\|
+2\gamma_n\delta_n\|G_n\|
+\gamma_n^2\|G_n\|^2\geq0.\label{eq:chks-remainder}
\end{align}
Since $\widetilde\theta_{n-p}$ is
$\mathcal G_{n-p}$-measurable, it follows from
\eqref{eq:chks-remainder} and
\eqref{eq:chks-adapted-moments} that
\[
\begin{aligned}
\mathbb E[R_n\mid\mathcal G_{n-p}]
&\leq K\gamma_n
\left(\mu_n+\delta_n+\frac{\delta_n}{\mu_n}\right)
\|\widetilde\theta_{n-p}\|+K\gamma_n(\delta_n^2+\delta_n)
+K\gamma_n^2/\mu_n\\
&\leq K\gamma_n\mu_n\|\widetilde\theta_{n-p}\|
+K\gamma_n^2/\mu_n,
\end{aligned}
\]
where the last inequality follows from
$\delta_n/\mu_n=O(\mu_n)$ and
$\delta_n=O(\gamma_n/\mu_n)$.
Taking expectations and applying the
Cauchy--Schwarz inequality give
\begin{equation}
\label{eq:chks-expected-remainder}
\mathbb ER_n
\leq K\gamma_n\mu_n\sqrt{\mathbb EV_{n-p}}
+K\gamma_n^2/\mu_n.
\end{equation}

\noindent\textit{Step 3.}
We prove the mean-square rate \eqref{eq:chks-mean-square-rate}.
The idea is to use \eqref{eq:chks-expected-remainder} to
derive a recursive inequality for $\mathbb EV_n$
from \eqref{eq:chks-lyapunov-recursion} and then iterate it.

By Minkowski's inequality and
\eqref{eq:chks-delay-distance},
$\sqrt{\mathbb EV_{n-p}}
\leq\sqrt{\mathbb EV_{n-1}}+\delta_n$.
Fix $b\in(2/3,2a\lambda)$, which is possible by
\eqref{eq:chks-parameter-choice}. By Young's inequality,
$K\mu_n\sqrt{\mathbb EV_{n-1}}
\leq(2\lambda-b/a)\mathbb EV_{n-1}+K\mu_n^2$.
Taking expectations in
\eqref{eq:chks-lyapunov-recursion} and using
\eqref{eq:chks-expected-remainder}, 
we obtain
\begin{align}
\ \ \mathbb EV_n
&\leq(1-2\lambda\gamma_n)\mathbb EV_{n-1}
+K\gamma_n\mu_n\sqrt{\mathbb EV_{n-p}}
+K\gamma_n^2/\mu_n\nonumber\\
&\leq(1-2\lambda\gamma_n)\mathbb EV_{n-1}
+K\gamma_n\mu_n\sqrt{\mathbb EV_{n-1}}
+K\gamma_n\mu_n\delta_n
+K\gamma_n^2/\mu_n\nonumber\\
&\leq(1\!-\!(b/a)\gamma_n)\mathbb EV_{n-1}
\!+\!K\gamma_n\mu_n^2\!+\!K\gamma_n^2/\mu_n
\ \text{(Young's inequality and $\delta_n\!=\!O(\mu_n^2)$)}
\nonumber\\
&\leq\left(1-\frac{b}{n}\right)
\mathbb EV_{n-1}+Kn^{-5/3}
\quad\text{(by \eqref{eq:chks-parameter-choice})}.
\label{eq:chks-mse-recursion}
\raisetag{-2em}
\end{align}
Iterating \eqref{eq:chks-mse-recursion}
from a sufficiently large $n_0>b$ gives
\[
\begin{aligned}
\mathbb EV_n
&\leq\mathbb EV_{n_0-1}
\prod_{k=n_0}^{n}
\left(1-\frac{b}{k}\right)
+K\sum_{j=n_0}^{n}j^{-5/3}
\prod_{k=j+1}^{n}
\left(1-\frac{b}{k}\right)\\
&\leq Kn^{-b}
\left(1+\sum_{j=n_0}^{n}j^{b-5/3}\right)=O(n^{-2/3}),
\end{aligned}
\]
where the second inequality follows from
$1-x\leq e^{-x}$ and the last follows from
$b>2/3$ and
$\sum_{j=n_0}^{n}j^{b-5/3}
=O(n^{b-2/3})$.

\noindent\textit{Step 4.}
We prove the almost sure rate \eqref{eq:chks-almost-sure-rate}.
The idea is to multiply \eqref{eq:chks-lyapunov-recursion}
by a suitable weight $\omega_n$ and use the mean-square
rate to prove the convergence of
$\sum_n\omega_n R_n$ and $\sum_n\omega_n\xi_n$.
The mean-square rate and \eqref{eq:chks-expected-remainder}
give $\mathbb ER_n=O(n^{-5/3})$.
Moreover, \eqref{eq:chks-kernel-moments} implies
$\mathbb E[\xi_n^2\mid\mathcal G_{n-p}]
\leq K\gamma_n^2\mu_n^{-1}
\|\widetilde\theta_{n-p}\|^2$,
so $\mathbb E\xi_n^2=O(n^{-7/3})$.
Fix $\varepsilon>0$ and set
$\omega_n=n^{2/3}/(\log n)^{1+\varepsilon}$ for $n\geq3$.
Increasing $n_0$, we have
\begin{equation}
\label{eq:chks-weighted-sums}
\left\{
\begin{aligned}
\sum_{n\geq n_0}\mathbb E[\omega_nR_n]
&\leq K\sum_{n\geq n_0}\frac1{n(\log n)^{1+\varepsilon}}
<\infty,\\
\sum_{n\geq n_0}\mathbb E[(\omega_n\xi_n)^2]
&\leq K\sum_{n\geq n_0}\frac1{n(\log n)^{2+2\varepsilon}}
<\infty.
\end{aligned}
\right.
\end{equation}
Since $R_n\geq0$, by the monotone convergence theorem
\cite[Theorem~1.5.7]{Durrett2019} and
\eqref{eq:chks-weighted-sums},
$\mathbb E[\sum_{n=n_0}^{\infty}\omega_nR_n]
=\sum_{n=n_0}^{\infty}\mathbb E[\omega_nR_n]<\infty$.
Hence, $\sum_{n=n_0}^{\infty}\omega_nR_n<\infty$ a.s.

For each $r\in\{0,\ldots,p-1\}$, the variables
$\omega_{r+kp}\xi_{r+kp}$ with $r+kp\geq n_0$ are martingale
differences with respect to $\{\mathcal G_{r+kp}\}_k$.
By the orthogonality of martingale differences
and the second bound in \eqref{eq:chks-weighted-sums},
Set $k_0=\lceil(n_0-r)/p\rceil$. Then
\[
\scalebox{0.9}{$\displaystyle
\mathbb E\left|
\sum_{k=k_0}^{m}\omega_{r+kp}\xi_{r+kp}
\right|^2
=\sum_{k=k_0}^{m}
\mathbb E[(\omega_{r+kp}\xi_{r+kp})^2]
\leq\sum_{n=n_0}^{\infty}
\mathbb E[(\omega_n\xi_n)^2]<\infty.
$}
\]
Thus, the partial sums are bounded in $L^2$.
By the martingale convergence theorem
\cite[Theorem~4.4.6]{Durrett2019},
each of the $p$ series converges a.s.
Hence, $\sum_{n=n_0}^{\infty}\omega_n\xi_n$
converges a.s.
Multiplying \eqref{eq:chks-lyapunov-recursion} by $\omega_n$ gives
$\omega_nV_n\leq (1-d_n)\omega_{n-1}V_{n-1}
+\omega_n(\xi_n+R_n)$, where
$d_n:=1-(\omega_n/\omega_{n-1})(1-2\lambda\gamma_n)$.
Since $\omega_n/\omega_{n-1}=1+2/(3n)+o(n^{-1})$,
it follows from \eqref{eq:chks-parameter-choice} that
$d_n=(2a\lambda-2/3)/n+o(n^{-1})$.
Thus, $0<d_n<1$ for all sufficiently large $n$ and
$\sum_{n=n_0}^{\infty}d_n=\infty$.
Increasing $n_0$ if necessary, and noting that
$\sum_{n=n_0}^{\infty}\omega_n(\xi_n+R_n)$ converges a.s.,
we obtain from \cite[Lemma~1]{AtchadeFortMoulines2017}
that $\omega_nV_n$ converges a.s. and
$\sum_{n=n_0}^{\infty}d_n\omega_{n-1}V_{n-1}<\infty$ a.s.
Since $\sum_{n=n_0}^{\infty}d_n=\infty$ and $\omega_nV_n\geq0$,
we obtain $\omega_nV_n\to0$ a.s.,
which proves \eqref{eq:chks-almost-sure-rate}.
\end{proof}

\section{Application to building thermal system identification}
\label{sec:practical-application}

We apply the proposed recursive identification algorithm to
temperature monitoring in a building.
The thermal dynamics of the target room are identified from
binary temperature observations without knowledge of the
noise distribution.
Based on the identified model and the measurements available
at time $k$, we predict whether the target room temperature
will exceed a fixed threshold five minutes later.

\textbf{Data and model.}
We use real measurement data from the FlexHouse experiment
described in \cite{SartoriEtAl2023}.\footnote{The data are available at
\url{https://doi.org/10.17632/xztfbtsgys.3}.}
From February 27 to March 5, 2009, the heaters in the three
building zones were driven by separate pseudo-random binary sequences.
The record contains 1,622 measurements taken at five-minute intervals,
including heater states, room temperatures, outdoor temperature, and solar radiation.

We take $y_{k+1}=T_{1,k+1}$ as the system output and describe the thermal
dynamics by the FIR model $y_{k+1}=\varphi_k^\top\theta+w_{k+1}$,
where $\theta$ is unknown and $w_{k+1}$ accounts for disturbances and
unmodeled dynamics.
To represent thermal inertia, we filter the target-room heater state $H_{1,k}$, the mean of the other
seven heater states $(H_{0,k}+\sum_{i=2}^{7}H_{i,k})/7$, the outdoor
temperature $T_{a,k}$, and the solar radiation $G_k$.
For each of these signals $u_k$, we form four filtered inputs
$z_k^{(\tau)}=\big(\sum_{j=0}^{191}e^{-j/\tau}u_{k-j}\big)/
\big(\sum_{j=0}^{191}e^{-j/\tau}\big)$, where
$\tau\in\{3,12,48,144\}$ corresponds to time scales of
15 minutes, 1 hour, 4 hours, and 12 hours, respectively.
To account for heat transfer between rooms, we also include
the temperatures $T_{i,k}$ and their differences
$T_{i,k}-T_{i,k-6}$ and $T_{i,k}-T_{i,k-24}$ for the
six selected rooms indexed by $i=2,\ldots,7$.
With an intercept as its first entry, $\varphi_k$ therefore
has $1+4\times4+6\times3=35$ components.

\textbf{Binary observations and data partition.}
We simulate a binary temperature sensor in the target room by retaining
only $s_{k+1}=\mathbf{1}_{\{y_{k+1}\le C\}}$.
Of the 1,430 usable pairs, the first 150 are used for
threshold calibration, the next 850 for parameter estimation, and the
last 430 for testing.
The median temperature of the first 150 pairs determines the fixed
threshold $C=18.9127963\,{}^\circ\mathrm{C}$.
The 850 parameter-estimation pairs contain 328 zeros and 522 ones.
The test set contains 306 zeros and 124 ones.
The 34 nonconstant features are standardized using the first 150
calibration inputs and the first 170 training inputs.
Positive lower bounds on the standard deviations are imposed to avoid
excessive scaling.

\textbf{Methods and parameter settings.}
For the numerical implementation, we use the equivalent score
representation $C-\varphi_k^\top\beta=\varphi_k^\top b$, where
$b=Ce_1-\beta$ and $e_1$ is the first coordinate vector.
We predict class 1 when $\varphi_k^\top b\ge 0$.
Let $t_k=2s_{k+1}-1$ and $m_k(b)=t_k\varphi_k^\top b$.

\begin{itemize}[leftmargin=1em,labelsep=0.4em,itemsep=2pt,topsep=3pt,parsep=0pt]

\item \emph{Recursive CHKS, Recursive Logistic, and Online SVM.}
We use Algorithm~\ref{alg:recursive-projected-gradient}
with $\mu=0.6$ for CHKS, and the logistic and squared hinge
losses for the other two methods, respectively.
All three start from $b_0=0$, project onto $[-8,8]^{35}$,
and use the step size
$\gamma_{k+1}=a/\big((1+(k+1)/100)^d
\max\{1,\|\varphi_k\|^2\}\big)$,
with $(a,d)=(1,0.25)$, $(20,0.5)$, and $(0.3,0.15)$,
respectively.

\item \emph{Recursive Projection (RP) and Quasi-Newton (QN).}
We implement the recursive projection algorithm in
\cite{GuoZhao2013} and the recursive quasi-Newton algorithm
in \cite{ZhangZhaoGuo2022} under both Gaussian and Laplace
noise models.

\item \emph{Batch Logistic and Batch SVM.}
Both methods use the regularization term $\lambda b^\top Rb/2$,
where $R=\operatorname{diag}(0,1,\ldots,1)$,
with $\lambda=10^{-3}$ and $10^{-5}$, respectively.
Both problems are solved using L-BFGS
\cite{NocedalWright2006} with projection onto $[-8,8]^{35}$.

\item \emph{Reference predictors.}
Analog ridge LS fits continuous temperature observations
with penalty $10^{-2}\beta^\top R\beta$ and thresholds
the predicted temperatures at $C$.
The other-room rule predicts class 1 if
$\sum_{i=2}^7 T_{i,k}/6\leq C$ and class 0 otherwise.

\end{itemize}

The CHKS and batch settings were retained from preliminary
experiments on the same record, including the reported test period.
For Recursive Logistic, Online SVM, and the four RP and QN variants,
the settings were selected by mean accuracy over three validation
folds within the 850 training pairs. The fitted models were then
evaluated on the final 430 pairs with their parameters fixed.
Further details are available at
\url{https://github.com/FTLgj/Recursive_Binary_Identification}.

\textbf{Results.}
Table~\ref{tab:flexhouse-prbs2} reports the prediction accuracy on the
430 test pairs and the computation times.
Balanced accuracy is the average of the prediction accuracies for the two classes.
All computation times are reported as the medians of ten runs in MATLAB R2025a
after one warm-up run.
Training and prediction times are measured separately, excluding data
preprocessing and hyperparameter selection.

\begin{table}[!htbp]
 \centering
 \caption{Prediction accuracy, number of errors, and computation
 times for the FlexHouse experiment.}
 \label{tab:flexhouse-prbs2}
 \small
 \setlength{\tabcolsep}{3pt}
 \begin{tabular*}{\linewidth}{@{\extracolsep{\fill}}lrrrrr@{}}
  \toprule
  & \multicolumn{2}{c}{Accuracy (\%)} & &
    \multicolumn{2}{c}{Time (ms)} \\
  \cmidrule(lr){2-3}\cmidrule(l){5-6}
  Method & Overall & Balanced & Errors & Fit & Predict \\
  \midrule
  Recursive CHKS
  & \textbf{98.37} & \textbf{97.66} & \textbf{7}
  & 0.49870 & 0.01610 \\
  Recursive Logistic
  & 90.70 & 92.74 & 40 & 0.35900 & 0.01210 \\
  Online SVM
  & 94.19 & 95.92 & 25 & 0.42075 & 0.01045 \\
  Batch Logistic
  & 92.09 & 86.29 & 34 & 16.19395 & 0.02820 \\
  Batch SVM
  & 87.91 & 79.27 & 52 & 31.58415 & 0.03510 \\
  Analog ridge LS
  & 93.02 & 87.90 & 30 & 0.05530 & 0.00830 \\
  Other-room threshold
  & 78.37 & 71.85 & 93 & 0 & 0.00175 \\
  \midrule
  RP (Gaussian)
  & 89.77 & 90.41 & 44 & 0.44030 & 0.01020 \\
  RP (Laplace)
  & 90.00 & 90.58 & 43 & 0.36620 & 0.00950 \\
  QN (Gaussian)
  & 90.93 & 92.19 & 39 & 9.00035 & 0.02540 \\
  QN (Laplace)
  & 92.56 & 93.57 & 32 & 1.39165 & 0.01295 \\
  \bottomrule
 \end{tabular*}
\end{table}

Table~\ref{tab:flexhouse-prbs2} shows that Recursive CHKS
achieves the highest overall accuracy (\!$98.37\%$\!) and balanced
accuracy ($97.66\%$) among the eleven methods.
It makes only 7 prediction errors on the 430 test pairs,
compared with 25 for Online SVM, the second most accurate
method, a reduction of $72\%$.
Without prior knowledge of the noise distribution,
Recursive CHKS also achieves higher prediction accuracy
than all four RP and QN variants.

\begin{figure}[!htbp]
 \centering
 \includegraphics[width=\linewidth]{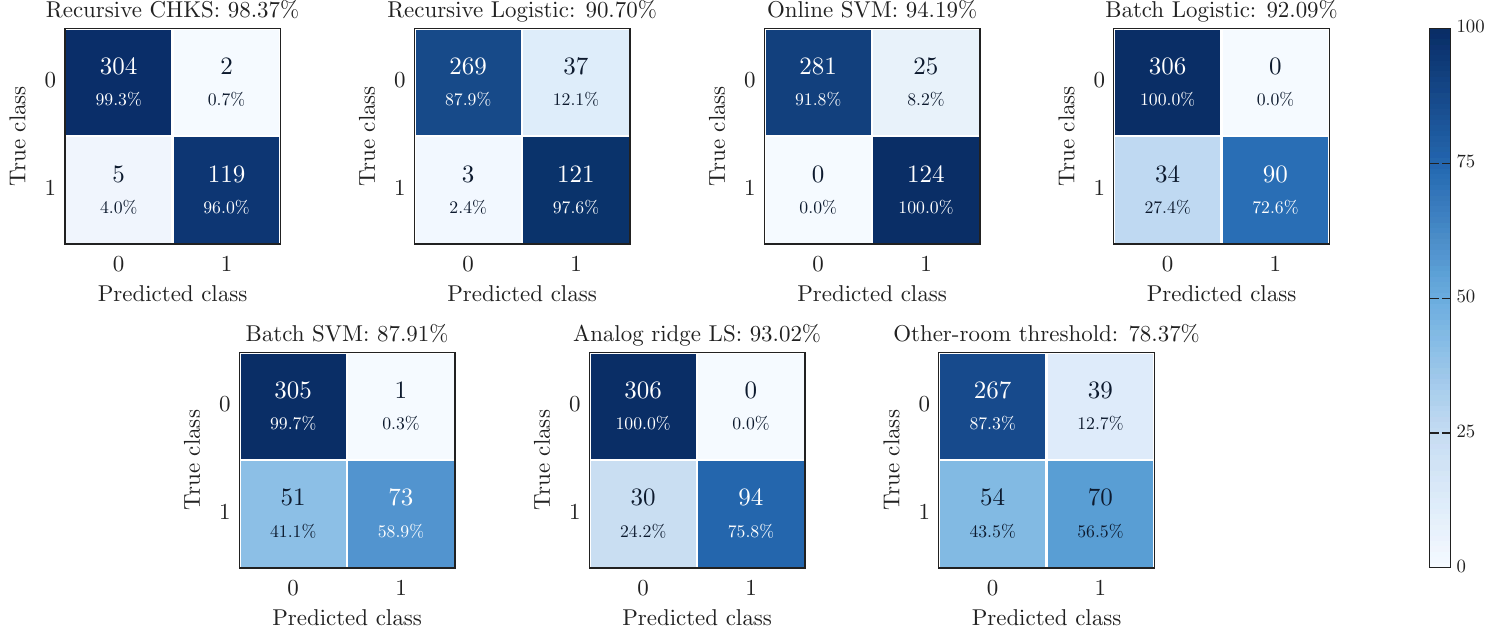}
 \caption{Confusion matrices of the eleven methods on the
 430 test pairs. Rows and columns correspond to the true
 and predicted classes, respectively. Each cell gives the
 number of predictions and the corresponding percentage
 within the true class.}
 \label{fig:flexhouse-prbs2-confusion}
\end{figure}

Figure~\ref{fig:flexhouse-prbs2-confusion} shows the
confusion matrices of the eleven methods.
Recursive CHKS correctly classifies 304 of the 306
observations above the threshold $C$ and 119 of the 124
observations at or below $C$, with accuracies of $99.35\%$
and $95.97\%$, respectively.
It is the only method that achieves an accuracy above
$95\%$ for both classes.
In particular, Recursive CHKS and QN (Laplace) each
produce five false alarms, but Recursive CHKS misses only
2 of the 306 threshold exceedances, compared with 27
for QN (Laplace).

Recursive CHKS processes all 850 training pairs in
$0.4987$~ms, with an average computation time of
$0.587\,\mu\mathrm{s}$ per update.
The fitting times of Batch Logistic and Batch SVM are
approximately 32 and 63 times that of Recursive CHKS,
respectively.
These results demonstrate that the proposed recursive
identification algorithm achieves high prediction accuracy
at a low computational cost using binary temperature
observations without specifying the noise distribution.

\section{Conclusions}
\label{sec:conclusions}

This paper demonstrates that stochastic FIR systems can be
consistently identified from binary observations generated by
a fixed nonzero threshold, even when the conditional noise
distributions are unknown and vary with time.
We establish strong consistency and an almost sure convergence
rate for the maximum-score estimator without imposing independence,
stationarity, or mixing conditions on the noise sequence.
Although global optimization of the maximum-score objective
is NP-hard when the FIR order is part of the problem input,
the proposed recursive identification algorithm preserves the
$n^{-1/3}$ order of convergence in the almost sure parameter
error bound, up to logarithmic factors.
These results establish a connection between the statistical
properties of maximum-score estimation and the computational
requirements of real-time system identification.
A practical application to building thermal
systems illustrate the prediction accuracy and computational
efficiency of the proposed algorithm.

Future research will investigate identification under adaptive
inputs and weaker excitation conditions, as well as the
extension to nonlinear systems, particularly those in  neural networks.

\section*{Acknowledgments}
The authors used AI tools to search for related references,
improve readability, and assist with coding.
All AI-assisted content was carefully reviewed and revised by the authors. The authors assume responsibility for all content.

\bibliographystyle{abbrvnat}
\bibliography{reference_unkown_noise}
\end{document}